\documentclass{amsart}
\usepackage[T1]{fontenc}
\usepackage{lmodern,amssymb,booktabs,microtype}
\DeclareMicrotypeSet[expansion]{textfonts}{encoding=T1,family=rm*}
\UseMicrotypeSet[expansion]{textfonts}
\usepackage{xcolor}
\usepackage[hidelinks]{hyperref}

\definecolor{emailblue}{HTML}{0645AD}
\hypersetup{
  pdftitle={Random ideal hyperbolic polytopes: Conformal corrections to the mean and universal Gaussian fluctuations},
  pdfauthor={Nikolay Abrosimov and Vitaliy Ogarko}
}

\newtheorem{thm}{Theorem}
\newtheorem{lem}[thm]{Lemma}
\newtheorem{cor}[thm]{Corollary}
\newcommand{\R}{\mathbb R}
\newcommand{\C}{\mathbb C}
\newcommand{\E}{\mathbb E}
\newcommand{\PP}{\mathbb P}
\newcommand{\HH}{\mathbb H}
\newcommand{\Var}{\operatorname{Var}}
\newcommand{\Cov}{\operatorname{Cov}}
\newcommand{\vol}{\operatorname{vol}}
\newcommand{\dd}{\,\mathrm d}
\newcommand{\Poi}{\mathcal P}
\newcommand{\X}{\mathcal X}
\newcommand{\arx}[1]{\href{https://arxiv.org/abs/#1}{\mbox{arXiv:#1}}}
\newcommand{\doi}[1]{doi: \href{https://doi.org/#1}{\mbox{#1}}}
\allowdisplaybreaks
\begin{document}

\title[Random ideal hyperbolic polytopes]{Random ideal hyperbolic polytopes:\\
Conformal corrections to the mean\\
and universal Gaussian fluctuations}

\author[N. Abrosimov]{Nikolay Abrosimov}
\address[Nikolay Abrosimov]{Sobolev Institute of Mathematics,
630090, Russia, Novosibirsk, Koptyug ave.\ 4}
\email{\href{mailto:abrosimov@math.nsc.ru}{\textcolor{emailblue}{abrosimov@math.nsc.ru}}}

\author[V. Ogarko]{Vitaliy Ogarko}
\address[Vitaliy Ogarko]{School of Earth and Oceans, The University of Western
Australia, 35 Stirling Highway, Perth WA 6009, Australia}
\email{\href{mailto:vitaliy.ogarko@uwa.edu.au}{\textcolor{emailblue}{vitaliy.ogarko@uwa.edu.au}}}
\date{15 December 2026}

\begin{abstract}
Let $V_n$ be the volume of the convex hull of $n$ independent
points on the ideal boundary of $\HH^{m+1}$, $m\ge2$, with common
positive $C^4$ density. The leading term of the mean is linear in
$n$ and independent of the density. In $\HH^3$ the difference from
the uniform mean tends to $-\pi$ times the Onofri deficit. For
$m\ge3$ the coefficient of $n^{1-2/m}$ is a negative multiple of
the total scalar curvature of the induced conformal metric. We
evaluate both coefficients and expand the uniform mean of Kabluchko
and Schange through the constant term. For every continuous positive
density the variance is asymptotic to $\tau_m^2 n$, where
$\tau_m^2>0$ depends only on $m$, and the standardized volume is
asymptotically normal with Kolmogorov error $O(n^{-1/2})$.
In $\HH^3$, for positive $C^4$ densities, the ratio of $V_n$ to
the supremal volume converges in $L^2$ to $\pi/(4v_3)$ and has
Gaussian fluctuations, even with finitely many prescribed vertices.
Here $v_3$ is the volume of a regular ideal tetrahedron. For even
$n$ we use the lattice quotient of Sleator, Tarjan and Thurston to
construct ideal polyhedra of volume $2nv_3-(3\pi/2)\log n+O(1)$.
\end{abstract}

\maketitle

\section{Introduction and main results}
Let $m\ge2$ and identify the ideal boundary of hyperbolic space
$\HH^{m+1}$ of curvature $-1$ with the unit sphere $S^m$.
We denote by $\sigma$ the normalized area measure on $S^m$ and
by $\omega_j$ the area of $S^j$. Let $\X_n$ consist of $n$
independent points with common distribution $f\dd\sigma$. Unless
otherwise stated, $f$ is strictly positive, $f\in C^4(S^m)$ and
$\int f\dd\sigma=1$.

For a finite set $A\subset S^m$, let $F(A)$ be the hyperbolic
$d$-volume of its convex hull, where $d=m+1$. Thus $F(A)=0$ if
the hull has dimension less than $d$. In the Klein model $F(A)$
is the integral of $(1-|z|^2)^{-(d+1)/2}$ over the Euclidean convex
hull of $A$. The singularity of this density on the sampling sphere
is essential to the asymptotics. We write $V_n=F(\X_n)$ and
$M_n(f)=\E V_n$.

\subsection*{Dependence of the mean on the sampling density}
For uniform points on $S^2$, Kabluchko and Schange
\cite[Theorem~1.1]{KS} proved that
\begin{equation}\label{ks}
 M_n(1)=\pi(n/2-H_{n-1}),\qquad H_j=\sum_{i=1}^j i^{-1}
 \quad(m=2,\ n\ge4).
\end{equation}
For $n=4$ the mean is $\pi/6$, as Marshall and Martin
\cite[Proposition~5.2]{MM} also obtain from the density of the
complex cross ratio. The general formulas for beta polytopes in
\cite[Theorems~3.4--3.5]{KS} give the uniform mean in every
dimension.

How does a change of sampling density affect the mean? In dimension
three the first term that can change is the constant. In higher
dimensions it is the term of order $n^{1-2/m}$.

Let $g_0$ be the round metric on $S^m$. The conformal metric
$g_f=f^{2/m}g_0$ has volume form $\omega_m f\dd\sigma$. With the
convention $\Delta=\operatorname{div}\nabla$ for the Laplacian
of $g_0$, its normalized scalar curvature is
\begin{equation}\label{curv}
 K_f=\frac{\operatorname{Scal}(g_f)}{m(m-1)}
 = f^{-2/m}\left(1-\frac{2}{m^2}\Delta\log f
                 -\frac{m-2}{m^3}|\nabla\log f|^2\right).
\end{equation}

\begin{thm}[Mean]\label{mean}
For $m=2$,
\begin{align}
 M_n(f)&=\pi(n/2-H_{n-1})-\pi J(f)+O_f(n^{-1}),\label{onofri}\\
 J(f)&=\int_{S^2}\left(\log f+\tfrac14|\nabla\log f|^2\right)\dd\sigma.\notag
\end{align}
For $m>2$ there are positive constants $a_m,b_m$ depending only
on $m$ such that
\begin{equation}\label{yam}
 M_n(f)=a_m n-b_m n^{1-2/m}\int K_f f\dd\sigma+o_f(n^{1-2/m}).
\end{equation}
For each fixed $f$ such that $f\dd\sigma$ is outside the M\"obius
orbit of $\sigma$, we have $M_n(f)<M_n(1)$ for all sufficiently
large $n$.
\end{thm}

To see the last assertion, observe that $J(f)\ge0$ by Onofri's
inequality. For $m>2$ put $u=f^{(m-2)/(2m)}$. Integration by
parts and the sharp Sobolev inequality on $S^m$ give
\[
 \int K_f f\dd\sigma=\int\left(u^2+\frac4{m(m-2)}|\nabla u|^2\right)\dd\sigma
 \ge \left(\int u^{2m/(m-2)}\dd\sigma\right)^{(m-2)/m}=1.
\]
In both inequalities the equality cases are precisely the conformal
images of $\sigma$ \cite{Beckner}. Since each such transformation
extends to a hyperbolic isometry, these distributions give the
same law of $V_n$ for every $n$. For other densities the threshold
in Theorem~\ref{mean} may depend on $f$.

\paragraph{The coefficients and the remainder.}
Put $a_2=\pi/2$. For $m\ge3$, Section~\ref{uniform} expresses
$a_m,b_m$ as averages over Euclidean simplices, evaluated in
\eqref{eq:masterpair}--\eqref{eq:oddI}. For $m=3,4$ see
\eqref{eq:closed4} and \eqref{eq:closed5}, respectively.
By \eqref{eq:allpowers} and \eqref{eq:path} the remainder in
\eqref{yam} is
\[
 \begin{cases}
  4\pi^2/3+O_f(n^{-1/3}),&m=3,\\
  (\pi^2/4)\log n+O_f(1),&m=4,\\
  O_f(n^{1-4/m}),&m\ge5 .
 \end{cases}
\]
For $m\ge5$ the next power of $n$ in the uniform expansion is
$n^{1-4/m}$, which dominates the logarithmic term when $m$ is
even. In Appendix~\ref{sec:allcoeff} we derive the expansion
through order one from the exact mean in \cite{KS}. For odd $m$
the constant term, and for even $m$ the logarithmic coefficient,
agree after rescaling with the corresponding terms for a truncated
hyperbolic ball \cite{Graham}. Section~\ref{uniform} also gives a
direct derivation of $a_3,b_3$ from \cite[Theorem~3.5, (3.12)]{KS}.

\paragraph{Origin of the curvature term.}
The curvature already enters the expected volume increment at $x$
(Lemma~\ref{increment}). In a M\"obius chart centred at $x$, normalize
the conformal factor to have value one and zero gradient at the
origin. By rotational invariance the Hessian enters only through its
trace, a multiple of $K_f(x)$. For a different occurrence of scalar
curvature, in the mean vertex count of a Poisson--Voronoi cell on a
Riemannian manifold, see \cite[arXiv version, Theorem~1.2(i), (1.5)]{CCE}.

In $\HH^3$, sending one vertex to infinity identifies the negative
of the hull volume with the Delaunay action of David and Eynard
\cite[arXiv version, Definitions~2.4--2.5 and (2.17)]{DavEy}. The tetrahedral
sum also appears in \cite[arXiv version, (2.7)]{CDE}. In those papers
the probability measure is defined on triangulations. In our
setting the triangulation is induced by independent points on the
sphere. Leibon \cite[Theorem~4.3 in the arXiv version]{Leibon}
obtains a related conformal energy by comparing volumes of ideal
prisms for negatively curved metrics.

\subsection*{Fluctuations}
Here it suffices that $f$ be continuous and strictly positive.
Write $\Phi$ for the standard normal distribution function.

\begin{thm}[Fluctuations]\label{clt}
There is a constant $0<\tau_m^2<\infty$ depending only on $m$
such that, for every continuous strictly positive density $f$,
\[
 \frac{\Var V_n}{n}\longrightarrow\tau_m^2,\qquad
 \sup_{z\in\R}\left|\PP\left\{\frac{V_n-\E V_n}{\sqrt{\Var V_n}}\le z\right\}
 -\Phi(z)\right|=O_f(n^{-1/2}),
\]
and both assertions remain valid if a fixed number of observations
are replaced by prescribed distinct points of $S^m$. In the latter
case the centring and scaling use the mean and variance of the
modified sample volume.
\end{thm}

For scale-invariant local scores on manifolds, independence of the
limiting variance from $f$ is familiar from
\cite[Theorem~3.2 and subsequent remarks]{PY}. For $V_n$ we use the
volume increment on adding a vertex. In Section~\ref{variance} we
compute the limiting binomial variance, prove positivity and apply
the normal approximation theorem of \cite{LSY}.

The local geometry is determined by empty balls of a Euclidean
Delaunay tessellation, as in the study of radii in \cite{EN}.
A related simplex integral arises in the Poisson hull of a horoball
studied by Besau, Gusakova and Th\"ale \cite{BGT}. Their leading
coefficient for the local volume ratio in dimension $m+1$ equals
$a_m$ (Section~\ref{uniform} and Appendix~\ref{sec:allcoeff}).
For sampling on smooth convex boundaries inside hyperbolic space
see Besau, Rosen and Th\"ale \cite[Example~1.2]{BRT}.
Fodor and Gr\"unfelder \cite{FG} obtain variance bounds for
sampling in hyperbolic convex bodies and study intrinsic volumes
of Euclidean beta polytopes. For expected $T$-functionals of
Euclidean polytopes generated by a positive density on the sphere
we refer to Hoehner, Li, Roysdon and Th\"ale \cite{HLRT}.

\subsection*{Comparison with the extremal volume}
Rivin \cite[\S4.4]{Rivin} fixed three ideal vertices and sampled
the remaining $n-3$ uniformly on $S^2$. For small $n$ he found
that the ratio of the mean volume to the numerically computed
maximum was close to $\log 2$. Questions~4 and~5 in \cite[\S7]{Rivin}
concern the growth of the volume and the limiting ratio.

\begin{thm}[A deterministic bound in dimension three]\label{max}
Let $L_n$ be the supremum of the volumes of convex ideal polyhedra
with $n$ vertices in $\HH^3$. Write $v_3=3\Lambda(\pi/3)$, where
$\Lambda(t)=-\int_0^t\log|2\sin s|\dd s$. Then
\[
 0\le 2nv_3-L_n\le (3\pi/2)\log n+O(1).
\]
\end{thm}

Sleator, Tarjan and Thurston \cite[Lemma~8]{STT} obtained a
logarithmic volume deficit for a triangulated sphere with
$n=10k^2+2$ vertices. On pp.~674--678 they discuss both the passage
to arbitrary $n$ and a quotient of the triangular lattice by a
half-turn. In Appendix~\ref{mesh} we use this quotient to construct
convex ideal polyhedra for even $n$. The coefficient $3\pi/2$ pertains to
this family. Whether it is optimal remains open. For the following
corollary it suffices that $2nv_3-L_n=O(\log n)$.

\begin{cor}[Ratio]\label{ratio}
For every strictly positive $C^4$ density on $S^2$, with or without
the prescribed vertices of Theorem~\ref{clt},
\[
 \frac{V_n}{L_n}\longrightarrow \frac{\pi}{4v_3}\quad\text{in }L^2,\qquad
 \sqrt n\left(\frac{V_n}{L_n}-\frac{\pi}{4v_3}\right)
 \ \Rightarrow\ N\left(0,\frac{\tau_2^2}{4v_3^2}\right).
\]
\end{cor}

For uniform sampling without prescribed vertices, \eqref{ks} and
$L_n=2nv_3+o(n)$ already give the limit of the mean ratio. In Rivin's
model Corollary~\ref{ratio} gives the same limit
$\pi/(4v_3)=0.7738358\ldots>\log 2$, together with the fluctuations.
The beta fits to finite samples in \cite{Rivin} and the arithmetic
of the maximizing configurations remain separate questions.

\section{Localization of the volume increment}
For $x\in S^m$ put $D_x F(A)=F(A\cup\{x\})-F(A)$ and write
$K=\operatorname{conv}(A)$ in the Klein model. This add-one cost
vanishes for $K$ empty or of dimension at most $d-2$. In dimension
$d-1$ it equals the $d$-volume of the cone from $x$ over $K$.
A sample of $N\ge d+1$ independent points with density $f$ spans
a full-dimensional hull almost surely.

Suppose $\dim K=d$. A facet is visible from $x$ precisely when
the open spherical cap cut off by its supporting hyperplane on the
side opposite $K$ contains $x$. This cap is empty. Following rays
from $x$ to their first intersection with $K$ decomposes the added
volume into cones over visible facets with disjoint interiors.
Almost surely the random points are in general position. With
prescribed points we triangulate any nonsimplicial facets. Each
resulting simplex has volume at most that of a regular ideal simplex
\cite{HM}.

\begin{lem}[Localization]\label{local}
Let the sample consist of $N$ independent points with density bounded
above and below by positive constants, together with at most $k$
deterministic points. For $0<r<r_0$ there is an event measurable with
respect to the restriction of the sample to the spherical ball
$B(x,r)$, of probability at least $1-C\exp(-cNr^m)$, on which every
empty cap containing $x$ has closure in $B(x,r)$. On this event the
points in the ball determine the increment, which is unchanged by
further insertions outside the ball. For every finite $q\ge1$ we have
$\sup_{x,N}\E|D_xF|^q<\infty$, uniformly over the choices of the
deterministic points for fixed $k$.
\end{lem}
\begin{proof}
Take an $r/64$-net of $B(x,r/2)$ of bounded cardinality, which exists
by spherical volume comparison. Require each ball of radius $r/64$
about a net point to contain a random point. Require the same of
$d+1$ disjoint balls of radius $\eta_m r$ in $B(x,r)$, with
$\eta_m>0$ sufficiently small, so that the local hull is almost surely
full-dimensional on this event. The lower bound on the density and
the union bound give the asserted probability estimate.

A cap containing $x$ whose closure reaches distance $r$ from $x$
has radius at least $r/2$. If the centre is within $r/4$ of $x$,
the cap contains $B(x,r/8)$. Otherwise it contains the ball of radius
$r/8$ centred at the point a distance $r/4$ from $x$ towards the
centre of the cap. In either case it contains one of the occupied
net balls. Thus the points of $B(x,r)$ alone suffice to decide which
facets are visible from $x$.

Apply this construction at successive radii $r_j=2^jN^{-1/m}$
up to $r_0$, starting at $j=0$. If the event first occurs at $r_j$,
the number of possible simplex bases bounds the increment by
$C(1+k+N_j)^d$, where $N_j$ counts the random points in $B(x,r_j)$.
By the binomial factorial moment formula and the upper bound on the
density, the moment of $1+N_j$ of any fixed order $s$ is
$O_s((1+2^{jm})^s)$. For $j\ge1$, Cauchy--Schwarz and the probability
bound for failure at $r_{j-1}$ give a summable majorant for the
contributions to the $q$th moment. The probability of failure at
every radius is exponentially small in $N$, whereas the number of
possible bases grows at most polynomially. Increasing the constant
covers the finitely many small values of $N$.
\end{proof}

For a homogeneous Poisson process $\Poi$ of unit intensity in $\R^m$,
let $Z(\Poi)$ be the sum of the volumes of the ideal simplices
$(0,y_1,\ldots,y_d)$ over unordered $d$-tuples of points of $\Poi$
whose open Euclidean circumball is empty and contains $0$. Here
$\R^m\cup\{\infty\}$ is the ideal boundary in the upper half-space
model. The Euclidean version of the preceding argument shows that
the sum is almost surely finite and has moments of all orders.
Since dilations leave the sum invariant, its law is the same for
every positive constant intensity.

\section{Curvature and the mean increment}\label{expansion}
We first compute the mean increment at a fixed boundary point $x$.
\begin{lem}\label{increment}
There are constants $A_m,B_m$ depending only on $m$ such that for
every positive $C^4$ density $f$,
\[
 \E D_xF(\X_N)=A_m+B_m K_f(x)N^{-2/m}
                  +O_f(N^{-4/m}+N^{-1-2/m}).
\]
The remainder is uniform in $x$ and over families of densities with
a common $C^4$ bound and a common positive lower bound.
\end{lem}
\begin{proof}
Choose a M\"obius chart centred at $x$ in which $g_f=e^{2w}|dz|^2$
with $w(0)=0$, $\nabla w(0)=0$. Indeed, in stereographic coordinates
one first obtains $w(0)=0$ by dilation. Precomposing the parametrization
with
\[
 z\mapsto\frac{z-|z|^2 b}{1-2b\cdot z+|b|^2|z|^2}
\]
adds $2b$ to the gradient of the logarithm of the length factor at
zero. The charts and their inverses admit uniform local bounds under
the hypotheses of the lemma. The sampling density with respect to
Lebesgue measure is $\rho=e^{mw}/\omega_m$. For $H=\nabla^2 w(0)$
the conformal change of scalar curvature in flat coordinates gives
$\operatorname{tr}H=-mK_f(x)/2$.

Set $\epsilon=(\omega_m/N)^{1/m}$ and write
$h(y)=\omega_m\rho(\epsilon y)$ in the coordinates $z=\epsilon y$.
For $Y=(y_1,\ldots,y_d)$ let $B=B(Y)$ be its open circumball,
$b_0=|B|$ and $W(Y)$ the hyperbolic volume of
$(0,y_1,\ldots,y_d)$. All integrals over $Y$ below are restricted to
$0\in B$. Up to an exponentially small error the mean increment is
\begin{equation}\label{tuple}
 \frac{(N)_d}{d!N^d}\int W(Y)\prod_{i=1}^d h(y_i)
 \left(1-\frac{\int_B h(y)\dd y}{N}\right)^{N-d}\dd Y ,
\end{equation}
where initially we require $\epsilon B$ to lie in a fixed small
neighbourhood of the origin in the chart. Here $(N)_d$ denotes the
falling factorial. Indeed, each visible facet contributes once for its
unordered set of $d$ vertices, and the remaining points must avoid
the associated cap. The chart and the dilation preserve hyperbolic
volume. Lemma~\ref{local} bounds the contribution of all other caps,
including those mapped to exteriors of balls.

Let $R$ be the circumradius of $Y$. Since $0\in B$, we have
$|y_i|\le2R$. By homogeneity the set of such tuples with $R\le t$
has Lebesgue measure $C_m t^{md}$. The lower bound on the chart
density bounds the probability of an empty ball by $C\exp(-cR^m)$.
Since $W$ is bounded, restricting \eqref{tuple} to $R\le\log N$
introduces an error smaller than any inverse power of $N$. On this
range
\[
 h(y)=1+\epsilon^2 Q(y)+\epsilon^3 P_3(y)+O(\epsilon^4|y|^4),
 \qquad Q(y)=\tfrac m2 y^\top H y ,
\]
where $P_3$ is a homogeneous cubic polynomial. Put
$G_N(s)=(1-s/N)_+^{N-d}$. After removal of the factor $W$, the
constant term in the expansion of the integrand is $G_N(b_0)$,
the quadratic term is
\[
 \epsilon^2\left(G_N(b_0)\sum_i Q(y_i)+G_N'(b_0)\int_B Q(y)\dd y\right),
\]
and the cubic term is obtained by replacing $Q$ by $P_3$ and
$\epsilon^2$ by $\epsilon^3$.

To estimate the remainder, put $\delta=\int_B(h-1)$. As $B$ lies
within distance $2R$ of the origin, we have
\begin{align*}
 \delta &=\epsilon^2\int_B Q+\epsilon^3\int_B P_3+
 O(\epsilon^4 b_0 R^4), &|\delta|&\le C\epsilon^2 b_0R^2,\\
 \prod_i h(y_i)&=1+\epsilon^2\sum_iQ(y_i)
 +\epsilon^3\sum_iP_3(y_i)+O(\epsilon^4 R^4).
\end{align*}
Since $\epsilon\log N=o(1)$, we have $|\delta|\le b_0/2$ for large
$N$. For $j=0,1,2$,
$G_N^{(j)}(s)=(-1)^j(N-d)_j N^{-j}(1-s/N)^{N-d-j}$,
so these derivatives are bounded in absolute value by $Ce^{-c b_0}$
between $b_0$ and $\int_B h$. The remainder in the linear Taylor
expansion of $G_N$ is at most $C\epsilon^4 b_0^2 R^4 e^{-c b_0}$.
Including the mixed terms in the product gives the bound
$C\epsilon^4 R^4(1+b_0)^2 e^{-c b_0}$.
The radial measure estimate and the bound on $W$ give an integrated
error of order $O(\epsilon^4)$. Both cubic terms integrate to zero,
since reflection $Y\mapsto-Y$ preserves $W$, the volume of $B$
and the restrictions on $Y$.

For $j=0,1$ the expansion
$(N-d-j)\log(1-s/N)=-s+O((s+s^2)/N)$ holds uniformly up to
$s=C(\log N)^m$. The error in the exponent is uniformly $o(1)$.
The prefactor in the derivative differs from $(-1)^j$ by $O(1/N)$,
whence $|G_N^{(j)}(s)-(-1)^j e^{-s}|\le C(1+s)^2e^{-s}/N$.
Together with $(N)_d/N^d=1+O(1/N)$ this gives a total error of
$O(\epsilon^2/N)$ in the quadratic term. We may now integrate this
term with its exponential weight over all radii, again at a cost
smaller than any inverse power of $N$. The resulting linear functional
of $H$ is orthogonally invariant and hence a multiple of its trace.
All estimates depend only on the dimension and the two bounds on $f$.
In particular they hold uniformly along the path $1+t(f-1)$,
$0\le t\le1$.

For the constant term we retain the binomial factor $G_N$ and extend
the integral to all radii. By scale invariance of $W$, the image of
$W\dd Y$ under $Y\mapsto b_0$ has density $C b_0^{d-1}$. There is no
term of order $N^{-1}$ in this contribution, since
\[
 \frac{(N)_d}{N^d}\int_0^N s^{d-1}(1-s/N)^{N-d}\dd s
 =(N)_d\,\mathrm B(d,N-d+1)=\Gamma(d).
\]
The Poisson empty-ball formula identifies $A_m$ with $\E Z(\Poi)$.
This completes the proof.
\end{proof}

\section{The mean volume}\label{uniform}
For $m=2$ and $N\ge4$, rotational invariance and subtraction of
successive terms in \eqref{ks} give $\E D_xF(\X_N)=\pi/2-\pi/N$
under uniform sampling. Thus $A_2=\pi/2$ and $B_2=-\pi$.
For a general density $f$, put $h=f-1$, $f_t=1+th$. Differentiate
the $n$-fold integral for the mean with respect to $t$. Since
$\int h=0$, we may subtract the volume of the hull of the other
$n-1$ points in each summand. By Lemma~\ref{increment},
\[
 \frac{\mathrm d}{\mathrm dt}M_n(f_t)
 = n\int h(x)\E_{f_t}D_xF(\X_{n-1})\dd\sigma(x)
 =-\pi\int h K_{f_t}\dd\sigma+O_f(n^{-1}).
\]
Integration by parts identifies the last integral with
$\mathrm dJ(f_t)/\mathrm dt$. Integrating from $0$ to $1$ and using
\eqref{ks} proves \eqref{onofri}.

For $m>2$ we determine $A_m$ and $B_m$ by first computing the two
leading terms of the uniform mean. For a cap of angular radius
$\theta<\pi/2$ put $s=\sin\theta$, $t=\cos\theta$,
$c_m=\omega_{m-1}/\omega_m$ and $\kappa=c_m/m$. Its normalized area is
\[
 p=c_m\int_0^\theta\sin^{m-1}v\dd v
  =\kappa s^m\left(1+\frac{m}{2(m+2)}s^2+O(s^4)\right).
\]
Let $T$ be the Euclidean simplex spanned by $d=m+1$ independent uniform
points on $S^{m-1}$, and denote its $m$-volume by $|T|$. After a
rotation, a simplex on the boundary of the cap has the form $(sT,t)$
in the Klein model. Consider the cone from the centre of the ball over
this simplex. The Lorentz boost
$(z',z_d)\mapsto(s z'/(1-t z_d),(z_d-t)/(1-t z_d))$ sends the base
to $(T,0)$ and the apex to $(0,-t)$. Parametrizing the image by
$((1-v)y,-vt)$ and substituting $u=v/(1-v)$ gives the cone volume
\[
 C_s(T)=t\int_T\int_0^\infty
  (1-|y|^2+2u+s^2u^2)^{-(m+2)/2}\dd u\dd y.
\]
Writing $a=1-|y|^2$ and differentiating at $s^2=0$, we obtain
\begin{align*}
 C_s(T)&=C_0(T)-s^2 C_1(T)+o(s^2),\\
 C_0(T)&=\frac1m\int_T a^{-m/2}\dd y,\qquad
 C_1(T)=\tfrac12 C_0(T)+\frac1{m(m-2)}\int_T a^{1-m/2}\dd y .
\end{align*}
The substitution $u=av/2$ reduces the derivative of the inner
integral to a beta integral, finite at zero precisely for $m>2$. For
nonnegative $s^2$ the absolute value of this derivative is bounded
by its absolute value at zero. Since $a\le1$ and $C_0$ is bounded
by the volume of a regular ideal simplex, dominated convergence
also applies to the expectation over $T$.

In the spherical change of variables of \cite{EN} the Jacobian is
$s^{m^2-1}m!|T|$ with respect to surface area for the centre,
$\dd\theta$ for the radius and product surface area for the vertices
$u_i$ of $T$. Indeed, the $d(m-1)$ directions tangent to the shape
spheres scale by $s$. In their orthogonal complements the remaining
Jacobian matrix has rows $(1,u_i^\top)$ up to signs. Choosing the
smaller cap determines the centre uniquely. Put
\[
 D_m=\frac{m!\,\omega_{m-1}^{d}}{\omega_m^{d-1}},\quad
 U=\E[|T|C_0(T)],\quad
 W=\E\left[|T|\left(C_1(T)+\frac{m(m-1)}{2(m+2)}C_0(T)\right)\right].
\]
Summing the volumes of the cones from the origin over the facets
gives, up to an exponentially small error,
\[
 M_n(1)=\binom nd \frac{D_m}{c_m}
 \int_0^{1/2}(1-p)^{n-d}s^{m(m-1)}
                 \E[|T|C_s(T)]\dd p .
\]
Here $(1-p)^{n-d}$ is the probability that the remaining points miss
the smaller cap. If the origin lies outside the hull, some hemisphere
is empty. A fixed finite net of caps bounds the probability of this
event by an exponentially decreasing function of $n$. Both the number
of facets and the volume grow at most polynomially on this event.
Substituting
$s^{m(m-1)}=(p/\kappa)^{m-1}
(1-\frac{m(m-1)}{2(m+2)}s^2+O(s^4))$
and evaluating the beta integrals gives
\[
 a_m=\frac{D_m U}{c_m\kappa^{m-1}m(m+1)},\qquad
 b_m=\frac{D_m W}{c_m\kappa^{m-1+2/m}m(m+1)}
                  \frac{\Gamma(m+2/m)}{\Gamma(m)}.
\]
Both constants are finite and strictly positive. Indeed,
$\binom nd\mathrm B(m,n-m)=n/(m(m+1))$, and the additional factor
$p^{2/m}$ in the integrand contributes a factor asymptotic to
$\Gamma(m+2/m)n^{-2/m}/\Gamma(m)$. To estimate the integrated
remainder, split the integral at a small fixed value of $p$. On
the first interval the remainder is bounded by an arbitrarily small
multiple of the second beta integral, and on the second interval it
is exponentially small.

Summing the expansion in Lemma~\ref{increment} for successive uniform
insertions and comparing coefficients gives
$A_m=a_m$, $B_m=-(1-2/m)b_m$. For general $f$ we integrate the mean
increment against $f\dd\sigma$ and sum from $N=m+2$ to $n-1$.
The initial mean is $O_f(1)$ and the sum of the remainders is
$o(n^{1-2/m})$. This proves \eqref{yam} and completes the proof
of Theorem~\ref{mean}.

\subsection*{The mean coefficients in dimensions three and four}
\paragraph{The logarithmic term for $m=2$.}
The factor $(m-2)^{-1}$ in the expression for $C_1$ cancels in
$(1-2/m)b_m$. Evaluating the resulting expression at $m=2$ leaves
only the term involving $\int_T a^{1-m/2}\dd y$. This substitution
uses the area moment of a random triangle and requires no analytic
continuation in the dimension. Since $c_2=1/2$, $\kappa=1/4$,
$D_2=\pi$ and $\E|T|^2=3/8$, we obtain
\[
 \frac{\pi\,\Gamma(3)}{(1/2)(1/4)^2\cdot 6\,\Gamma(2)}
 \frac{\E|T|^2}{4}=\pi.
\]
To compute the area moment, express twice the signed area as the
sum of the sines of the three successive differences of independent
uniform angles on the circle. The mixed terms have mean zero, and
each squared sine has mean $1/2$.

We can also recover the logarithmic term directly from the cone
integral. For $m=2$ put $q=s^2$ and
$I(q,a)=\int_0^\infty(a+2u+qu^2)^{-2}\dd u$.
Substituting $u=av$ gives
\[
 -\partial_q I(q,a)=2\int_0^\infty
 \frac{v^2}{(1+2v+qa v^2)^3}\dd v
 =\tfrac14\log(1/(qa))+O(1).
\]
On $[1,1/(qa)]$ the integrand differs from $1/(4v)$ by at most
$C(v^{-2}+qa)$, and the integrals over the two complementary
intervals are bounded. Integrating in $q$ and using
$\int_{|y|<1}|\log(1-|y|^2)|\dd y<\infty$ together with the bound on
$C_0$ yields $C_s=C_0-\tfrac14|T|s^2\log(1/s^2)+O(s^2)$ uniformly
in $T$. The coefficient of $-\log n$ in the facet integral is therefore
$D_2\E|T|^2/(4c_2\kappa^2\cdot 3)=\pi$. Indeed,
$\binom n3\mathrm B(3,n-2)=1/3$, and the corresponding beta average
of $\log(1/p)$ is $H_n-H_2$. This agrees with \eqref{ks}.

\paragraph{Uniform ideal hulls in $\HH^4$.}
For $m=3$ we evaluate the two shape averages by expanding the exact
mean of Kabluchko and Schange \cite[Theorem~3.5, (3.12)]{KS} at fixed
$d=4$ as $n\to\infty$. In their notation take $n\ge5$ and
$\beta_i=-1$ for all $i$, so that $\gamma_i=1$. Put
\[
 \begin{aligned}
 P(x)&=\tfrac12+(x+\sin(2x)/2)/\pi,\\
 \mathcal{A}_j&=\int_\R\frac{P(ix)^j}{\cosh^{1+2j}x}\dd x,\qquad
 \mathcal{B}_j(n)=\int_{-\pi/2}^{\pi/2}\cos^{2j-1}x\,P(x)^{n-j}\dd x.
 \end{aligned}
\]
The definition of $P$ incorporates the normalizing factor $2/\pi$.
Only subsets of cardinalities one and three occur, whence
\[
 M_n(1)=\frac{4\pi}{3}
 \left(\pi-2n\mathcal{A}_1 \mathcal{B}_1(n)-n(n-1)(n-2)\mathcal{A}_3 \mathcal{B}_3(n)\right).
\]
By parity $\mathcal{A}_1=\pi/4$. Put $y=1-P(x)$, $s=\cos x$ and
$\kappa=2/(3\pi)$. On reversing the limits of integration, the
measure in $\mathcal{B}_j$ becomes $(\pi/2)s^{2j-3}(1-y)^{n-j}\dd y$.
Near $y=0$ the cap expansion gives $y=\kappa s^3(1+3s^2/10+O(s^4))$.
Inverting this relation gives the two expansions
\[
 s^{-1}=(\kappa/y)^{1/3}(1+O(y^{2/3})),\qquad
 s^3=(y/\kappa)(1-\tfrac3{10}(y/\kappa)^{2/3}+O(y^{4/3})).
\]
The contribution away from zero is exponentially small. Integrating
the powers of $y$ by the beta integral gives
$M_n(1)=a_3 n-b_3 n^{1/3}+4\pi^2/3+O(n^{-1/3})$, where
\begin{align*}
 a_3&=-2\pi^2 \mathcal{A}_3/(3\kappa)\simeq1.03034897,\\
 b_3&=\tfrac3{10}a_3\kappa^{-2/3}\Gamma(8/3)
       +\tfrac{4\pi^2}{3}\mathcal{A}_1\kappa^{1/3}\Gamma(2/3)\simeq9.65499780 .
\end{align*}
By uniqueness of the coefficients these expressions agree with the
shape formulas above. The decimal values are obtained by quadrature.

\paragraph{Evaluation of the constants.}
Let $J_k=\int_{\R}\operatorname{sech}^k x\dd x$ and
$K_7=\int_{\R}x^2\operatorname{sech}^7 x\dd x$.
For $k>0$ the substitution $u=e^{2x}$ gives
\[
 \int_{\R}e^{itx}\operatorname{sech}^k x\dd x
  =2^{k-1}\mathrm B((k+it)/2,(k-it)/2).
\]
By exponential decay we may differentiate twice at zero to obtain
$K_7=J_7\psi_1(7/2)/2$, where $\psi_1=(\log\Gamma)''$.
The series $\psi_1(y)=\sum_{j\ge0}(y+j)^{-2}$ for $y>0$ gives
$\psi_1(7/2)=\pi^2/2-4(1+1/9+1/25)$.
The imaginary part of the integrand in $\mathcal{A}_3$ is odd, and
\[
 \Re(P(ix)^3)=\tfrac18-\tfrac{3}{2\pi^2}(x+\sinh x\cosh x)^2 .
\]
Upon integration against $\operatorname{sech}^7 x$, the cross term
in the square contributes
$2\int_\R x\sinh x\,\operatorname{sech}^6 x\dd x=2J_5/5$ by parts.
The last term contributes $J_3-J_5$. At $t=0$ the beta integral gives
$J_3=\pi/2$, $J_5=3\pi/8$ and $J_7=5\pi/16$. Hence
\[
 \mathcal{A}_3=J_7/8-\frac{3}{2\pi^2}(K_7+J_3-3J_5/5)
     =\frac{128-15\pi^2}{192\pi}.
\]
Substitution of $\kappa=2/(3\pi)$ and $\Gamma(8/3)=10\Gamma(2/3)/9$
in the formulas for $a_3$ and $b_3$ gives
\[
 a_3=-\pi^3\mathcal A_3,\qquad
 b_3=\frac{\Gamma(2/3)}{3}\kappa^{-2/3}
          \left(a_3+\frac{2\pi^2}{3}\right).
\]
Thus the coefficients of Theorem~\ref{mean} for $m=3$ are
\begin{equation}\label{eq:closed4}
 a_3=\frac{\pi^2(15\pi^2-128)}{192},\qquad
 b_3=\frac{5\sqrt[3]{18}\,\pi^{14/3}\Gamma(2/3)}{384}.
\end{equation}

\paragraph{A triangle in the Klein disk.}
The integral $\mathcal A_3$ also occurs in the mean area computed by
Kabluchko and Schange \cite[Example~4.14]{KS}. Let $\mu$ denote the
expected hyperbolic area of a triangle with three independent vertices
uniformly distributed with respect to Euclidean area in the Klein
disk. Taking $d=2$, $n=3$ and $\beta_i=0$ in
\cite[Theorem~3.5, (3.11)]{KS} gives $\gamma_i=1$ as in dimension
four. Only the full triple contributes. In their notation,
$a(7;2,2,2)=(\pi/2)^3\mathcal A_3$ and $b(5;\varnothing)=16/15$.
Hence
\[
 \mu=-2\cdot6\cdot\frac{16}{15}\mathcal A_3
     =-\frac{64}{5}\mathcal A_3,\qquad
 a_3=\frac{5\pi^3}{64}\mu .
\]
Their value $\mu=\pi-128/(15\pi)$ and the preceding relation between
$a_3$ and $b_3$ yield another derivation of \eqref{eq:closed4}.

\paragraph{A Poisson hull in a horoball.}
The coefficient $a_3$ also occurs in the low-intensity asymptotics
of the expected local volume ratio $V_\gamma$ of Besau, Gusakova
and Th\"ale \cite[Corollary~19]{BGT}. In the upper half-space model,
adjoining $\infty$ to the four vertices of $T$ gives the ideal
simplex over $T$ bounded below by the unit hemisphere. Its volume is
\[
 G_{4,0}=\int_T\int_{\sqrt{1-|y|^2}}^\infty h^{-4}\dd h\dd y
        =C_0(T).
\]
Taking $d=4$ and $\ell=0$ in the definition following (8) of \cite{BGT}
gives $\Delta_3=|T|$. The spherical measure has mass $4\pi$ on $S^2$,
so $C_{4,0}=(4\pi)^4U/27$. Since the Euclidean unit ball in $\R^3$
has volume $4\pi/3$, their corollary gives
\[
 \lim_{\gamma\downarrow0}\frac{\E V_\gamma}{\gamma}
 =\frac{2!\,3^2}{4(4\pi/3)^3} C_{4,0}
 =\frac{243}{128\pi^3}C_{4,0}=18\pi U=a_3 .
\]
Consequently \eqref{eq:closed4} yields
\[
 C_{4,0}=\frac{2\pi^5(15\pi^2-128)}{729},
\]
complementing the calculation for $d=3$ in \cite[Proposition~20]{BGT}.

\paragraph{Simulation of the shape averages.}
To estimate the coefficients independently of the preceding
one-dimensional integrals, let $y$ be conditionally uniform in $T$
and set $a=1-|y|^2$. For $m=3$ the shape formulas give
\begin{align*}
 U&=\tfrac13\E[|T|^2a^{-3/2}],&
 W&=\tfrac{11}{10}U+\tfrac13\E[|T|^2a^{-1/2}],\\
 a_3&=18\pi U,&
 b_3&=18\pi(3\pi/2)^{2/3}\frac{\Gamma(11/3)}{\Gamma(3)}W .
\end{align*}
Under uniform sampling of $y$, the integrand defining $U$ has
infinite second moment because of the singularities at the vertices.
Partition the barycentric simplex according to the largest coordinate.
By exchangeability it suffices to integrate over the region where the
zeroth coordinate is largest and multiply by four. Write
$\lambda=(1-s,sq)$ with $q$ uniform on the two-simplex. The radial
measure is $3s^2\dd s$, restricted to $s\le M=(1+\max_i q_i)^{-1}$.
We sample $s=M R^{2/3}$ with $R$ uniform on $[0,1]$ and independent
of $q,T$. For the vertices $u_i$ of $T$ put
\[
 H=a/s=(1-s)\sum_{i=1}^3 q_i|u_i-u_0|^2+
 s\sum_{1\le i<j\le3} q_i q_j |u_i-u_j|^2 .
\]
By the identity $4\cdot3s^2 a^{-3/2}\dd s=8(M/H)^{3/2}\dd R$,
the two singular factors become $8(M/H)^{3/2}$ and
$8a(M/H)^{3/2}$. To verify finiteness of the variances write
$r_i=|u_i-u_0|$. Since $1-s\ge1/4$, the conditional expectation of
$H^{-3}$ over $q$ is at most $64/\prod_i r_i^2$. Indeed,
$\E_q(\sum q_i r_i^2)^{-3}=1/\prod_i r_i^2$ follows by integrating
$\exp(-\sum r_i^2 x_i)$ over the positive octant using $x=tq$.
Hadamard's inequality $6|T|\le\prod_i r_i$ then cancels the
singularity in the second moment.

We sampled $1\,600\,000$ independent tetrahedra with $200$ conditional
draws per tetrahedron. The standard errors are computed from the
independent tetrahedron averages.
\begin{center}
\begin{tabular}{@{}lrrr@{}}
\toprule
Coefficient & Shape simulation & Standard error & Quadrature\\
\midrule
$a_3$ & $1.03178$ & $0.00105$ & $1.03034897$\\
$b_3$ & $9.66992$ & $0.01017$ & $9.65499780$\\
\bottomrule
\end{tabular}
\end{center}
The estimates of $a_3$ and $b_3$ exceed the corresponding quadrature
values by $1.36$ and $1.47$ standard errors, respectively.

\section{Variance and normal approximation}\label{variance}
We first derive a representation of the limiting variance which
allows us to prove its strict positivity for the binomial input.
Let $\Poi_t,\Poi'_{1-t},\Poi''_{1-t}$ be independent homogeneous
Poisson processes on $\R^m$ with the indicated intensities. Put
\begin{align}
 c(t)&=\Cov\big(Z(\Poi_t\cup\Poi'_{1-t}),
                    Z(\Poi_t\cup\Poi''_{1-t})\big),\qquad
 \tau_m^2=\int_0^1 c(t)\dd t . \label{cov}
\end{align}
The process $\Poi_t$ enters both arguments of $Z$, as in the
Poisson covariance identity obtained by thinning
\cite[Theorem~20.3, (20.17), p.~215]{LP}. For a sample of fixed
size the centring term in the covariance comes from the two distinct
insertion sites in \eqref{doob} below.

Conditionally on $\Poi_t$, the two random variables in \eqref{cov}
are independent and identically distributed. Hence $c(t)$ is the
variance of their common conditional mean. In particular, $c(t)\ge0$.
To see that $c$ is continuous, construct the three processes by
independent uniform time marks on three unit intensity Poisson
processes. On a bounded window the restrictions are almost surely
locally constant at each fixed $t$. By the localization and moment
bounds the error in restricting the covariance to the window tends
to zero uniformly in $t$ as the window increases to $\R^m$. Thus $c$
is continuous on $[0,1]$.

\paragraph{Local convergence.}
In stereographic coordinates centred at $x$ let $\rho$ denote the
sampling density and dilate by $(N\rho(0))^{1/m}$. On bounded windows
a block of $\alpha N+o(N)$ observations converges in distribution
to a homogeneous Poisson process of intensity $\alpha$. Indeed, the
counts in disjoint windows are multinomial, with cell probabilities
asymptotic to the respective volumes divided by $N$, and the
conditional densities in the windows converge to the uniform densities.
At distinct fixed sites the corresponding shrinking neighbourhoods
are eventually disjoint. The limits are therefore independent even
for observations from the same block. At the same site a common
block gives the same limiting process in both configurations.

Stereographic projection takes small caps to Euclidean balls, and
dilations extend to hyperbolic isometries. On a fixed window we sum
only over empty circumballs contained in the window, so no assumption
on the dimension of the local hull is needed. For a ball as window
the truncated sum is almost surely continuous at the limiting
configuration. Cospherical ties, affine degeneracies and equality
in the radius or containment conditions have probability zero.
By Lemma~\ref{local} and its Euclidean counterpart the truncation
error tends to zero in every fixed moment as the window grows,
uniformly for large $N$. The joint convergence thus extends to
expectations of products of increments.

\paragraph{Martingale differences.}
Let $D_i$ denote the $i$th difference of the Doob martingale of $V_n$
associated with $X_1,\dots,X_n$ in this order. Write $A$ for the
first $i-1$ observations. Let $B,C$ be independent samples of size
$n-i$ and $x,y$ two further observations, all independent of one
another and of $A$. With $\delta_x(S)=D_xF(S)$ we have
\begin{equation}\label{doob}
 \E D_i^2=
 \E\left[\delta_x(A\cup B)\delta_x(A\cup C)\right]
 -\E\left[\delta_x(A\cup B)\delta_y(A\cup C)\right].
\end{equation}
Indeed, given $A$, the conditional mean of $V_n$ at $X_i=x$ differs
from $\E_B\delta_x(A\cup B)$ by a quantity independent of $x$.
Expanding its conditional variance gives \eqref{doob}.

Suppose that $i/n\to t$. Given $x$, the first product in
\eqref{doob} has limiting expectation equal to the expectation
of the product in \eqref{cov}. In the second product $x\ne y$
almost surely, so the limiting expectation is $(\E Z)^2$. The
moment bounds are uniform in the insertion sites and permit
integration over $x,y$. Thus $\E D_i^2\to c(t)$ along every such
sequence. By compactness and continuity of $c$ the difference
$\E D_i^2-c(i/n)$ tends to zero uniformly in $i$. Orthogonality
of the martingale differences and Riemann summation now yield
$\Var(V_n)/n\to\tau_m^2$.

\paragraph{Strict positivity.}
Let $u_1,\ldots,u_d$ be the vertices of a regular simplex inscribed
in $S^{m-1}$ and take $b$ in the interior of the Euclidean simplex
$[u_1,\ldots,u_d]$. Put $p_i=u_i-b$. If a ball with centre $z$
contains $0$ and has none of the $p_i$ in its interior, then
$2z\cdot p_i\le |p_i|^2$ for all $i$. Since the convex hull of the
$p_i$ contains a neighbourhood of $0$, these inequalities bound
$|z|$ and hence the radius of the ball. For fixed $b$ the bounds
hold uniformly under sufficiently small perturbations of the $p_i$.
Their circumball contains $0$ in its interior, since $|b|<1$.

Choose disjoint small neighbourhoods of the $p_i$ and a ball large
enough to contain all the possible circumballs just described.
With positive probability $\Poi$ has exactly one point in each
neighbourhood and no further point in the large ball. On this event
just one simplex contributes to $Z$, and by translation invariance
its volume can be made arbitrarily close to
$\vol_{\HH^d}(b,u_1,\ldots,u_d)$ by shrinking the neighbourhoods.

This last volume is a nonconstant real analytic function of $b$ on
the open unit ball. Indeed, in the Klein model the volume of a simplex
with distinct ideal vertices $q_0,\ldots,q_d$ is the absolute value
of its affine determinant times the integral over the barycentric
simplex of
\[
 \left(\sum_{i<j}\lambda_i\lambda_j|q_i-q_j|^2\right)^{-(d+1)/2}.
\]
For vertices with pairwise distances bounded below, the sum in
parentheses is comparable to $1-\max\lambda_i$. The resulting
majorant is integrable for $d>1$. Factoring out the value of the
sum at a reference configuration, we may expand the remaining
factor by a uniformly convergent binomial series in a neighbourhood
of this configuration. This proves analyticity wherever the
determinant is nonzero. For $|b|<1$ the determinant is nonzero
since the sphere through the $u_i$ is the unit sphere. As $b$
tends to any other point of this sphere, the determinant tends to
zero and the integral stays bounded. The volume is positive at $b=0$.
By analyticity it cannot be constant on the interior of the smaller
simplex either. Two choices of $b$ there give disjoint intervals of
values of $Z$, each of positive probability. Thus $c(1)=\Var Z>0$.
Continuity and nonnegativity of $c$ imply $\tau_m^2>0$.

\paragraph{Rate of normal approximation.}
For a fixed set $P$ of prescribed points we apply the binomial
difference bound of Lachi\`eze-Rey, Schulte and Yukich
\cite[Theorem 3.2 in the arXiv version]{LSY} to the unmarked
functional $F_P(S)=F(S\cup P)$. Finite facet tests, triangulation
and integration give measurability, and the volume is polynomially
bounded in the number of vertices. For the $(4+p)$-moment condition
on first differences we take $p=2$. With at most two further
insertions the sample contains $N-1-|A|\ge N-3$ random points
and at most $|P|+2$ deterministic points. Lemma~\ref{local} applies
uniformly in their positions since only the random points enter
the occupancy condition.

For $r=d_S(x,y)$ apply the same lemma at radius $\min(r/2,r_0/2)$
to obtain
\[
 \sup_{|A|\le1}\PP\{D_yD_x F_P(\X_{N-2-|A|}\cup A)\ne0\}
 \le C e^{-c N r^m}.
\]
Indeed, on the localization event all the caps contributing to
$D_x$ lie in the test ball both before and after insertion of $y$.
The caps and their bases, with the same subdivisions if necessary,
are therefore unchanged. For $r\ge r_0$ the displayed bound follows
on decreasing $c$, since $r\le\pi$. The kernel $\psi'_N$ in the
cited theorem is obtained by raising the probability to the power
$p/(8+2p)$. Integration in polar coordinates about $x$ gives an
integral in $y$ of order $O(1/N)$ uniformly in $x$. Moreover,
$\Gamma'_N\le N$. Writing $s_N^2=\Var F_P(\X_N)$, we obtain for
the three terms of the bound, respectively,
\[
 O\left(\frac{\sqrt N}{s_N^2}\right),\quad
 O\left(\frac{\sqrt N}{s_N^2}\right),\quad
 O\left(\frac{\sqrt N}{s_N^2}+\frac N{s_N^3}
                   +\frac{N^{3/2}+N}{s_N^4}\right).
\]
By the first-difference estimate the change in volume on adjoining
a fixed number of points is bounded in $L^2$ uniformly in $N$.
The reverse triangle inequality applied to the centred volumes gives
$s_N^2/N\to\tau_m^2$ also for fixed $P$. Each term is consequently
$O(N^{-1/2})$, proving Theorem~\ref{clt}.

\paragraph{Prescribed vertices in dimension three.}
Adjoin the $k$ distinct points of $P$ successively to $N=n-k$
independent uniform points. By Lemma~\ref{local} and the positive
separation of the prescribed points, each increment agrees with
the increment for insertion into the original random sample except
on an event of exponentially small probability. The polynomial
volume bound and \eqref{ks} therefore give
\begin{equation}\label{pin}
 \E F_P(\X_N)=\pi(N/2-H_{N-1})+k(\pi/2-\pi/N)+O_P(e^{-c_P N}).
\end{equation}
Subtracting \eqref{ks} at $n$ gives
$\pi\sum_{j=0}^{k-1}((N+j)^{-1}-N^{-1})+O_P(e^{-c_P N})$,
which is $O_P(n^{-2})$. The subscript $P$ denotes dependence of the
constants on the prescribed set. For a general smooth density $f$,
the same argument with Lemma~\ref{increment} shows that replacing
$k$ observations by the prescribed points changes the mean by
$O_{f,P}(n^{-1})$.

\section{The volume ratio in dimension three}
Coning the triangulated boundary from one vertex gives at most
$2n-4$ ideal tetrahedra of volume at most $v_3$ each. Hence
$L_n\le 2nv_3$.

\paragraph{The icosahedral construction.}
The conformal icosahedral construction of \cite[Lemma~8]{STT} gives
a logarithmic loss for $n_k=10k^2+2$. The quadratic expansion in
the shape of a triangle involves the quotient $g''/g'$ for the
conformal map $g$, as in Appendix~\ref{mesh}.
Since \cite[Lemma~7]{STT} allows the algebraic volume of a mapped
triangulation, an application to $L_n$ requires a comparison with
the volume of the convex hull. In Appendix~\ref{mesh} we verify
strict emptiness of the circumdisks to show that the triangles
in question are supporting facets.

We record why a bound $2n_kv_3-L_{n_k}=O(\log n_k)$ for convex hulls
at these sizes would suffice. First, $L_{a+b-3}\ge L_a+L_b$.
Choose hulls with volumes arbitrarily close to the two suprema and
perturb their vertices into general position. The volumes vary
continuously under such perturbations. Indeed, along a subsequence
one may keep the combinatorics of a coning triangulation fixed and
use continuity of simplex volumes at distinct endpoints. By an
isometry identify a triangular face of the first hull with one of
the second so that the two hulls lie on opposite sides of their
common face. Their convex hull contains both with disjoint interiors
and has exactly $a+b-3$ extreme ideal points.

For $n\ge12$ write $l=\lfloor(n-2)/10\rfloor$ as a sum of $j\le4$
positive squares by the four-square theorem. Repeated gluing gives
a hull with $10l+3-j$ vertices. This number is at most $n$ and differs
from it by a bounded amount. Adding the remaining vertices can only
increase the volume, so the logarithmic bound extends to all
sufficiently large $n$.

\begin{proof}[Proof of Corollary~\ref{ratio}]
Theorem~\ref{max}, proved independently in Appendix~\ref{mesh}, gives
$L_n=2nv_3+O(\log n)$. By \eqref{onofri} and the estimate following
\eqref{pin}, $\E V_n=\pi n/2+O_{f,P}(\log n)$. Thus
\[
 \frac{\E V_n}{L_n}-\frac{\pi}{4v_3}
     =O_{f,P}\!\left(\frac{\log n}{n}\right),
 \qquad
 \Var\!\left(\frac{V_n}{L_n}\right)
     \sim \frac{\tau_2^2}{4v_3^2 n}
\]
by Theorem~\ref{clt}. These two estimates give the $L^2$ convergence.
Since the error in the mean is $o(n^{-1/2})$ and
$n/L_n\to1/(2v_3)$, the asserted Gaussian limit follows from
Theorem~\ref{clt}.
\end{proof}

\section{Numerical results and open questions}
Sending one vertex to infinity, we computed the volume by summing
the absolute values of the Bloch--Wigner dilogarithm at $(c-a)/(b-a)$
over the triangles $abc$ of the planar Delaunay triangulation of the
remaining vertices.

We considered uniform sampling, uniform sampling with three prescribed
vertices $0,1,\infty$, and sampling from the density
$f=e^{-2z^2}/Z$, where $z$ is the last spherical coordinate and
$Z=\int_0^1e^{-2t^2}\dd t$. For the latter density \eqref{onofri}
gives a limiting difference from the uniform mean of
$-\pi(-2/3-\log Z+8/15)=-1.19566\ldots$.

\begin{center}\small
\begin{tabular}{@{}rrrrrr@{}}
\toprule
$n$ & Runs per law & Uniform & Prescribed & Nonuniform & Nonuniform shift (SE)\\
\midrule
4 & 12000 & .0210 & .0210 & .0210 & $-0.026\ (0.003)$\\
12 & 8000 & .0687 & .0707 & .0789 & $-0.329\ (0.011)$\\
64 & 6000 & .0961 & .0973 & .0991 & $-0.889\ (0.033)$\\
256 & 4000 & .1027 & .1033 & .1037 & $-1.089\ (0.081)$\\
1024 & 2000 & .1037 & .1092 & .0979 & $-1.113\ (0.224)$\\
4096 & 600 & .1043 & .1027 & .1086 & $-0.368\ (0.861)$\\
\bottomrule
\end{tabular}
\end{center}
\noindent The middle three columns give the sample variances divided
by $n$. The last column gives the nonuniform sample mean less the
exact uniform mean, with its standard error in parentheses. As $n$
increases, the standard error makes it difficult to estimate a
difference of constant order. For the prescribed sample at $n=4096$
the mean was $2.35$ below the uniform mean (standard error $0.84$).
In an independent repetition with $6000$ samples the difference was
$-0.064$ (standard error $0.267$), and the sample variance divided
by $n$ was $0.10436$. The table gives the original estimates.

For a paired estimate of the difference we used the same longitude
and the same quantile of the vertical coordinate under the two
sampling laws. The limiting difference is $-1.19566$ to five
decimal places.
\begin{center}\small
\begin{tabular}{@{}lrrrrr@{}}
\toprule
$n$ & 32 & 64 & 128 & 256 & 512\\
\midrule
Pairs & 20000 & 20000 & 15000 & 15000 & 8000\\
Mean shift & $-0.679$ & $-0.866$ & $-1.006$ & $-1.091$ & $-1.177$\\
Standard error & $0.006$ & $0.008$ & $0.013$ & $0.019$ & $0.037$\\
\bottomrule
\end{tabular}
\end{center}
We also estimated the mean increment at a fixed site $x$. By
Lemma~\ref{increment}, $N(\E D_xF-\pi/2)/\pi$ tends to $-K_f(x)$.
For the nonuniform density the limits are $-3Z$ at the equator
and $3Ze^2$ at the pole. Standard errors are given in parentheses.
\begin{center}\small
\begin{tabular}{@{}lrrrrr@{}}
\toprule
$N$ & 50 & 100 & 200 & 400 & Limit\\
\midrule
Runs per case & 40000 & 40000 & 40000 & 30000 & \\
Uniform & $-0.973\ (.041)$ & $-0.929\ (.083)$ & $-0.819\ (.168)$ & $-1.234\ (.390)$ & $-1$\\
Equator & $-1.755\ (.040)$ & $-1.877\ (.082)$ & $-1.807\ (.168)$ & $-1.784\ (.386)$ & $-1.794$\\
Pole & $3.195\ (.045)$ & $5.396\ (.091)$ & $7.176\ (.180)$ & $9.885\ (.410)$ & $13.26$\\
\bottomrule
\end{tabular}
\end{center}
For each $N$ we used the same underlying uniform variates in the
uniform and equatorial experiments. The standard errors are those
of the individual estimates.

At $n=512$ the paired estimate lies within one standard error of
the limit. At $N=400$ the estimate at the pole still falls short
of its limit by more than eight standard errors. The finite-sample
bias near the minimum of the density is appreciable even at this
sample size. The simulations do not determine the rate of convergence.

Our bounds leave the order of $2nv_3-L_n$ undetermined. It would also be of interest
to evaluate \eqref{cov} in closed form and to decide whether, for
each fixed $n$, the uniform law maximizes the expected volume among
all boundary densities, up to conformal transformations.

\appendix
\section{An explicit realization of the lattice quotient}\label{mesh}

We use the lattice quotient of Sleator, Tarjan and Thurston
\cite[pp.~674--675]{STT}. If $v,w$ form a basis of a lattice $L$,
the half-turns about $0,v,w$ generate the translations by $2L$
together with the involution $z\mapsto-z$. Indeed, composing the
half-turn about $0$ with either of the others gives a translation
by twice the corresponding basis vector. To prove Theorem~\ref{max}
we realize the quotient on the Riemann sphere by a Weierstrass
function and show that all but a bounded number of the resulting
triangles are faces of the convex hull.

In the upper half-space model put one ideal vertex at $\infty$.
A circle through three finite vertices bounds a \emph{strictly empty}
disk if the closed disk contains no other vertex. Such a triple spans
a triangular facet, and the cone over it from $\infty$ has volume
$\sum_{i=1}^3\Lambda(\alpha_i)$, where the $\alpha_i$ are the angles of
the Euclidean triangle \cite[Theorem~7.2.1, p.~160]{Milnor}. Near the equilateral triangle the
deficit from $v_3$ is $O(\sum_i(\alpha_i-\pi/3)^2)$, since the linear
term in the Taylor expansion vanishes by the angle sum.

\begin{lem}\label{torus}
For every sufficiently large even $n$ there is a set of $n$ points in
$\C\cup\{\infty\}$ containing $\infty$ for which at least $2n-O(1)$
triples of finite points have strictly empty circumdisks. Summed over
the corresponding triangles, the squared deviations of the angles
from $\pi/3$ are $O(\log n)$.
\end{lem}
\begin{proof}
Let $N=(n-2)/2$, $h=N^{-1/2}$, and $\Lambda_0=\mathbb Z+
e^{i\pi/3}\mathbb Z$. In the indicated basis of $\Lambda_0$ let $L$
be the sublattice generated by $(j,1),(r,q)$, where
$j=\lfloor\sqrt N\rfloor$, $q=\lceil N/j\rceil$, $r=jq-N$.
The index of $L$ is $N$. The corresponding bases of $2hL$ lie in
a compact set of nonsingular bases, since their vectors have bounded
length and their determinants are bounded away from zero. The equilateral triangulation induced by
$h\Lambda_0$ on $T=\C/(2hL)$ has $4N$ vertices and $8N$ triangles.
The four fixed points of $z\mapsto-z$ form the set $B=hL/(2hL)$ of
half-periods, all of them vertices. The involution pairs the triangles,
since an invariant triangle would have its centroid in $B$.

The Weierstrass function $w=\wp_{2hL}$ defined by the normally
convergent series
\[
 w(z)=z^{-2}+\sum_{\lambda\in 2hL\setminus\{0\}}
       ((z-\lambda)^{-2}-\lambda^{-2})
\]
is even and has a double pole at zero. Absolute convergence of
the differentiated series gives periodicity of $w'$. For each basis
period the additive constant in the translation formula for $w$
vanishes by evenness at the two opposite half-periods. Since $w$ has a single double pole on $T$, the argument
principle gives two preimages of each finite value, counted with
multiplicity. The fibres are therefore the orbits $\{z,-z\}$, with
simple ramification at the four fixed points. The mesh vertices have
$2N+2=n$ distinct images.

For a triangle with centroid $z$ put $r_z=\operatorname{dist}_T(z,B)$.
Retain those triangles with $r_z>Kh$, where $K$ is a sufficiently
large absolute constant. For each such $z$, uniformly for $|\zeta|\le 2$,
\begin{equation}\label{dist}
 \frac{w(z+h\zeta)-w(z)}{h w'(z)}
       =\zeta+O(h/r_z).
\end{equation}
Indeed, $|w''/w'|\le C/\operatorname{dist}_T(\cdot,B)$.
To see this, note that $w'$ has a simple zero at each finite branch point and a
triple pole at zero. Compactness of the family of period bases and
normal convergence of the differentiated series give a uniform bound
for $w''/w'$ off small disjoint disks of fixed radius about $B$.
In each disk multiplication by the local coordinate removes the
simple pole of $w''/w'$, so the maximum principle gives the required
estimate throughout the disk. Integrating the logarithmic derivative
along line segments and then integrating $w'$ gives \eqref{dist}.

In the $\zeta$-plane the vertices of the triangle lie at distance
$1/\sqrt3$ from the origin, and the nearest other mesh point is at
distance $2/\sqrt3$. Choose $K$ so that the error in \eqref{dist} is
less than $0.05$ and the closed circumdisk of the normalized images
lies in the disk of radius $0.8$ about zero. This is possible by
continuity of the circumcircle at an equilateral triangle.
By Rouch\'e's theorem each point of the latter disk has a unique
preimage in $|\zeta|<1$. If the point is the image of a mesh vertex,
both its lifts are mesh vertices, since the mesh is invariant under
$z\mapsto-z$. The only mesh vertices in $|\zeta|<1$ are the three
under consideration. This proves strict emptiness.

Moreover, the six lifts of a retained triple lie in two triangles
with centroids $z,-z$. The distance between the two triangles is
at least $2r_z-O(h)$, since $\operatorname{dist}_T(z,-z)=2r_z$.
A mesh edge cannot join them for our choice of $K$. Hence distinct
pairs of retained triangles give distinct triples. Smooth dependence
of the angles on the vertices near an equilateral triangle gives an
error of $O(h/r_z)$ in each angle.

Only $O(1)$ triangles have $r_z\le Kh$. The separation of the centroids
bounds their number in each dyadic annulus $R\le r_z<2R$ by
$O((R/h)^2)$. Each such annulus contributes $O(1)$ to the sum of
squared deviations, and there are $O(\log n)$ annuli.
\end{proof}

\paragraph{Volume deficit of the lattice construction.}
For the convex hull of the vertex images in Lemma~\ref{torus} we
obtain the more precise volume estimate
\begin{equation}\label{sharpmesh}
 2nv_3-\tfrac{3\pi}{2}\log n+O(1)\qquad(n\ \text{even}).
\end{equation}
Let $p=w''/w'$ in the flat coordinate, and write the vertices of a
retained triangle as $z+\xi_i$. The three $\xi_i$ sum to zero and
have modulus $h/\sqrt3$. Divide the side lengths of the image
triangle by $h|w'(z)|$. The logarithm of the resulting length
opposite vertex $i$ is
$-\Re(p(z)\xi_i)/2+O((h/r_z)^2)$.
Indeed the quadratic term of the Taylor expansion contributes
$p(z)(\xi_j+\xi_k)/2$ to the normalized divided difference.
For the remainder, Cauchy's estimate gives $p'=O(r_z^{-2})$ and
$w'''/w'=p'+p^2$.
By the sine rule, the variation of each logarithmic length equals
that of the logarithmic circumradius plus $\cot(\pi/3)=1/\sqrt3$
times the corresponding angle variation. Both the angle variations
and the logarithmic length variations sum to zero. Thus the
circumradius has zero first variation, and the angle variations are
$\sqrt3$ times those of the logarithmic lengths. Since
$\sum_i(\Re(p\xi_i))^2=h^2|p|^2/2$, expansion of $\Lambda$ at
$\pi/3$ gives the volume deficit of one tetrahedron as
\[
 \frac{\sqrt3}{16}h^2|p(z)|^2+O((h/r_z)^3).
\]
The dyadic estimate in the proof of Lemma~\ref{torus} bounds the sum
of the remainders by $O(1)$. Replacing $|p(z)|^2$ by its average
over the triangle incurs a further total error of $O(1)$, since
the gradient of $|p|^2$ is $O(r_z^{-3})$ there.
Each triangle has area $\sqrt3 h^2/4$, and each pair contributes
once. Up to $O(1)$, the total deficit is therefore $1/8$ of the
integral of $|p|^2$ on the complement in $T$ of the disks of radius
$Kh$ about $B$. Moving the boundary of any such disk by one mesh
length changes the integral by $O(1)$.

At the three simple zeros and the triple pole of $w'$ the residues
of $p$ are $1,1,1,-3$, respectively. Integrating the squared
moduli of the principal parts gives $2\pi(3+9)\log(1/h)+O(1)$, with a uniform error by compactness.
Lemma~\ref{torus} accounts for all but $O(1)$ of the at most $2n-4$
tetrahedra in a triangulation obtained by coning from $\infty$.
Since each has volume at most $v_3$ and
$\log(1/h)=\tfrac12\log n+O(1)$, this proves \eqref{sharpmesh}.
The calculation leaves open the optimality of the logarithmic
coefficient among all convex ideal polyhedra.

For $n=6402,12802,25602$ the computed deficits were
$43.780,47.023,50.383$, respectively. In the last triangulation a
smaller numerical tolerance was required to retain all vertices.
The program verifies vertex inclusion, orientation and the local
empty-circle condition to floating-point precision.

\begin{proof}[Conclusion of the proof of Theorem~\ref{max}]
Equation~\eqref{sharpmesh} gives the asserted bound for even $n$.
For odd $n$ adjoin a new ideal point to the configuration with
$n-1$ vertices. Strict convexity of the sphere ensures that all
$n$ points are extreme. The volume cannot decrease, and replacing
$2(n-1)v_3$ by $2nv_3$ adds only a constant to the deficit.
\end{proof}

\section{Coefficients in higher dimensions}\label{sec:allcoeff}

For $m\ge3$ we express the coefficients in Theorem~\ref{mean} in
terms of two moments of a single function. We obtain these moments
first from the simplex integrals in Section~\ref{uniform} and then
by expanding $M_n(1)$ through its constant term.
Corollary~\ref{cor:path} compares the means for uniform and
nonuniform samples.

Put $h=m/2$, $r=m-1$, $\delta=2/m$ and
\[
 c=\frac{\Gamma((m+1)/2)}{\sqrt\pi\,\Gamma(m/2)},\qquad
 \kappa=\frac{c}{m},\qquad
 \nu_m=\frac{\pi^{m/2}}{\Gamma(1+m/2)},\qquad K=\frac{2\nu_m\kappa}{m}.
\]
Here $\nu_m$ is the volume of the Euclidean unit $m$-ball. Define
\begin{equation}\label{eq:Ldef}
 L(x)=\frac{m}{\sinh^r x}\int_0^x\sinh^r u\dd u,\qquad
 \mathcal I_j=\int_0^\infty L(x)^j\frac{\dd x}{\sinh x}
 \quad(j=1,2,\ldots).
\end{equation}
These integrals converge since $L(x)\sim x$ at zero and
$L(x)\to m/r$ at infinity.

\begin{thm}\label{thm:allcoeff}
The coefficients in \eqref{yam} are given by
\begin{equation}\label{eq:masterpair}
\begin{aligned}
 a_m&=K\mathcal I_m,\\
 b_m&=K\kappa^{-\delta}\left[
 \frac{m(m-2)\Gamma(m-1+\delta)}{2(m+2)(m-2)!}\mathcal I_m
 +\frac{(m-1)\Gamma(m-3+\delta)}{(m-3)!}\mathcal I_{m-2}\right].
\end{aligned}
\end{equation}
If $m=2h$ is even, put
\[
 Q(v)=\sum_{k=0}^{h-1}(-v)^k
 \frac{\binom{m-1}{h-1-k}}{\binom{m-1}{h-1}} .
\]
Then
\begin{equation}\label{eq:evenI}
 \mathcal I_j=2^{j-1}\sum_{k=0}^{j(h-1)}
 \frac{[v^k]Q(v)^j}{k+j/2}.
\end{equation}
If $m=2p+1$ is odd, put $F(z)=\int_0^z\sinh^{2p}u\dd u$ and
$\eta=mF(i\pi)=i(-1)^p/\kappa$. Let $E_j$ denote the Euler polynomial
characterized by $E_j(t+1)+E_j(t)=2t^j$. Then for odd $j$,
\begin{equation}\label{eq:oddI}
 \mathcal I_j=\frac{\pi i}{2}\,[z^{rj}]
  \left(\frac{z}{\sinh z}\right)^{rj+1}
  \eta^j E_j\left(\frac{mF(z)}{\eta}\right).
\end{equation}
\end{thm}

Both evaluations require only finitely many Taylor coefficients.
For even $m$ and even $j$, \eqref{eq:evenI} amounts to integrating
the polynomial in \cite[Lemma~4.12]{KS}. For odd $m$ and odd $j$,
\eqref{eq:oddI} also follows by reflection from Kabluchko's residue
formula \cite[Proposition~5.14]{Kab}. We give direct proofs below
and derive the two correspondences after Lemma~\ref{lem:exactshort}.

\paragraph{The case of $\HH^5$.}
For $m=4$ we have $\kappa=3/16$, $K=3\pi^2/64$ and $Q(v)=1-v/3$.
Consequently
\[
 \mathcal I_2=2\left(1-\frac13+\frac1{27}\right)=\frac{38}{27},
 \qquad
 \mathcal I_4=8\left(\frac12-\frac49+\frac16-\frac4{135}
                         +\frac1{486}\right)=\frac{1892}{1215}.
\]
In \eqref{eq:masterpair} the coefficients of $\mathcal I_4$ and
$\mathcal I_2$ inside the brackets are $5\sqrt\pi/8$ and
$3\sqrt\pi/2$, respectively. Thus
\begin{equation}\label{eq:closed5}
 \boxed{\displaystyle
 a_4=\frac{473\pi^2}{6480},\qquad
 b_4=\frac{1499\sqrt3\,\pi^{5/2}}{7776}.}
\end{equation}
For $m=3$, \eqref{eq:oddI} gives $\mathcal I_1=3\pi^2/16$ and
$\mathcal I_3=9\pi^2(15\pi^2-128)/1024$.
Substitution in \eqref{eq:masterpair} recovers \eqref{eq:closed4} in the form
$a_3=\pi^2(15\pi^2-128)/192$ and
$b_3=5\pi^4(3\pi/2)^{2/3}\Gamma(2/3)/192$.
The table gives numerical values of the coefficients for $3\le m\le8$.

\begin{center}
\begin{tabular}{@{}ccrr@{}}
\toprule
$m$ & Ambient space & $a_m$ & $b_m$\\
\midrule
3 & $\HH^4$ & 1.030348969639 & 9.654997802291\\
4 & $\HH^5$ & 0.720420197796 & 5.840912361486\\
5 & $\HH^6$ & 0.508040167882 & 4.130606788304\\
6 & $\HH^7$ & 0.353893715104 & 2.991777457488\\
7 & $\HH^8$ & 0.241350385957 & 2.145014612136\\
8 & $\HH^9$ & 0.160525235888 & 1.504274394219\\
\bottomrule
\end{tabular}
\end{center}

\subsection{Reduction of the simplex averages}\label{sec:shapetransform}
Let $T$ be the convex hull of $m+1$ independent points
$u_0,\ldots,u_m$ distributed uniformly on $S^{m-1}$. Write $|T|$
for its Euclidean $m$-volume. Conditionally on $T$, let $Y$ be
uniformly distributed in $T$ and put $R=|Y|$. With
$\alpha=m(m-1)/(2(m+2))$, the simplex integrals of
Section~\ref{uniform} take the form
\begin{align}
 U&=\frac1m\E[|T|^2(1-R^2)^{-h}],\notag\\
 W&=(\tfrac12+\alpha)U+
       \frac{\E[|T|^2(1-R^2)^{1-h}]}{m(m-2)},\label{eq:shapesVW}\\
 a_m&=P_m U,\qquad
 b_m=P_m\kappa^{-\delta}\frac{\Gamma(m+\delta)}{\Gamma(m)}W,\qquad
 P_m=\frac{m!\,m^{m-1}\nu_m}{m+1}.\notag
\end{align}
One factor $|T|$ comes from the change of variables in
Section~\ref{uniform}, the other from writing the integral over $T$
as a conditional expectation times $|T|$.

\begin{lem}\label{lem:transform}
Let $u$ be uniformly distributed on $S^{m-1}$. For $0\le s<1$ put
\[
 D(s)=m\E\frac{u_2^2}{1-\sqrt s\,u_1}
     =\sum_{k\ge0}\frac{(1/2)_k}{(h+1)_k}s^k ,
\]
where $(a)_k$ denotes the rising factorial. Then
\begin{equation}\label{eq:weightedG}
 G(s):=\E[|T|^2(1-sR^2)^{-h-1/2}]
       =\frac{m+1}{m!\,m^m}D(s)^m .
\end{equation}
\end{lem}

\begin{proof}
Put $F_*(s)=\E[|T|^2(1-\sqrt s\,Y_1)^{-m-1}]$.
Conditionally on the vertices, the barycentric coordinates
$\lambda_i$ of $Y$ are uniformly distributed on the standard simplex.
For positive $a_i$ the expectation of
$(\sum_i\lambda_i a_i)^{-m-1}$ under this distribution equals
$\prod_i a_i^{-1}$. This follows on integrating
$\exp(-\sum_i a_i x_i)$ over the positive orthant with the substitution
$x_i=t\lambda_i$, as in the Dirichlet transform of Letac and Piccioni
\cite[arXiv version, proof of Theorem~1, (4)]{LetacPiccioni}. Hence
\[
 F_*(s)=\E\left[|T|^2\prod_{i=0}^m (1-\sqrt s\,u_{i,1})^{-1}\right]
 =\frac{(m+1)!}{(m!)^2}\det\E\frac{w w^\top}{1-\sqrt s\,u_1},
 \qquad w=(1,u^\top)^\top.
\]
For the second equality, write $m!|T|$ as the absolute value of
the determinant with rows $(1,u_i^\top)$, expand its square and
use independence. Equivalently, one may normalize the tilted measure
and apply \cite[Lemma~3.1, p.~2621]{PWZ}.
Put $B=D/m$ and $A=\E[u_1^2/(1-\sqrt s\,u_1)]$. By symmetry the matrix
in the determinant is block diagonal, with $m-1$ scalar blocks $B$
and one block
\[
 \begin{pmatrix}1+sA&\sqrt s\,A\\ \sqrt s\,A&A\end{pmatrix}.
\]
The full determinant is therefore $AB^{m-1}$. The identities
$\E u_1^{2k}=(1/2)_k/(h)_k$ and
$\E[u_2^2\mid u_1]=(1-u_1^2)/(m-1)$ give the series for $D$
and $A=B+2sB'$. Hence
\[
 F_*(s)=\frac{m+1}{m!}\left(B^m+\frac{s}{h}(B^m)'\right).
\]
On the other hand, rotation invariance gives $F_*=G+sG'/h$.
Indeed, by the spherical moment formula and the duplication formula
for rising factorials, the coefficient of $s^k$ in $F_*$ is
$(h+1)_k/(h)_k=1+k/h$ times the corresponding coefficient in $G$.
All the series converge absolutely for $0\le s<1$. Comparison of
coefficients now proves \eqref{eq:weightedG}.
\end{proof}

\paragraph{The law of the interior point.}
Weight the distribution of $T$ by $|T|^2/\E|T|^2$, keeping $Y$
conditionally uniform, and denote expectation under this law by
$\E_*$. The resulting distribution of $T$ is that of the normalized
volume-weighted Poisson--Delaunay simplex
\cite[Theorem~2.3, $\mu=0$]{GT}. By the Ruben--Miles decomposition
\cite[Theorem~2.4, $d=m+2$, $k=m+1$]{KSt} one obtains the same
distribution by taking $m+1$ independent uniform points on $S^{m+1}$
and normalizing the simplex in its affine hull.

Under this weighting $Y$ has the distribution of a convex combination
of $m$ independent uniform points in the unit $m$-ball with
Dirichlet$(1,\ldots,1)$ weights independent of the points.
Indeed, the spherical moment and duplication formulas give
$\E_* (1-\sqrt s\,Y_1)^{-m}=G(s)/G(0)=D(s)^m$.
A uniform point in the ball is the projection onto the first $m$
coordinates of a uniform point on $S^{m+1}$. Its first coordinate
$X$ therefore satisfies $\E(1-\sqrt s\,X)^{-1}=D(s)$.
By \cite[Theorem~1]{LetacPiccioni} the transform of the first
coordinate of the convex combination is also $D(s)^m$.
The moments determine the two marginal laws on $[-1,1]$, and
rotation invariance gives the assertion.

\begin{proof}[Proof of \eqref{eq:masterpair} from the shape averages]
The two powers of $1-R^2$ in \eqref{eq:shapesVW} arise by integrating
$G(s)$ against the beta distributions with parameters $(h,1/2)$ and
$(h-1,3/2)$, respectively. Indeed, for $0\le z<1$ and $a,b>0$,
\[
 \int_0^1 \frac{s^{a-1}(1-s)^{b-1}}{\mathrm B(a,b)}
               (1-sz)^{-a-b}\dd s=(1-z)^{-a}
\]
by the binomial series. Tonelli's theorem permits the interchange of integrals.
Since $\mathrm B(h,1/2)^{-1}=c$ and
$\mathrm B(h-1,3/2)^{-1}=(m-2)c$, it follows that
\begin{align*}
 P_m U&=\int_0^1\dd\mu(s),\qquad
 P_m W=\int_0^1(\alpha-\tfrac12+1/s)\dd\mu(s),\\
 \dd\mu(s)&=\frac{c\nu_m}{m^2}s^{h-1} D(s)^m\frac{\dd s}{\sqrt{1-s}}.
\end{align*}
The power series for $D$ yields $(1-s)(D+2sD')=m-rD$.
Consequently $\tanh x\,D(\tanh^2 x)$ satisfies
$L'=m-r\coth x\,L$ and is bounded at zero. Multiplication by the
integrating factor $\sinh^r x$ identifies this solution with
\eqref{eq:Ldef}. Under the substitution $s=\tanh^2x$, the measure
becomes $K L(x)^m\dd x/\sinh x$. This proves the formula for $a_m$.
In the integral for $P_m W$, the term $1/s$ is integrable precisely
when $m>2$.

Write $J=\int_0^\infty\coth x\,L^{m-1}\dd x/\sinh x$ and
$I_*=\int_0^\infty\coth^2 x\,L^m\dd x/\sinh x$.
Integrating the derivatives of $L^{m-1}/\sinh x$ and
$\coth x\,L^m/\sinh x$ gives
\[
 (r^2+1)J=mr\mathcal I_{m-2},\qquad
 (mr+2)I_*=\mathcal I_m+m^2 J .
\]
The boundary terms vanish at both endpoints since $m>2$.
We have $P_m W=K[(\alpha-1/2)\mathcal I_m+I_*]$. Eliminating
$J$ and $I_*$ and substituting in \eqref{eq:shapesVW} gives the
formula for $b_m$ in \eqref{eq:masterpair}, since
$mr+2=m(m-1+\delta)$ and $r^2+1=m(m-2+\delta)$ permit the use of
the recurrence for the gamma function.
\end{proof}

\subsection{Finite evaluation of the moments}
\begin{proof}[Proof of \eqref{eq:evenI} and \eqref{eq:oddI}]
For even $m$, set $t=\tanh(x/2)$. Then $\dd x/\sinh x=\dd t/t$.
Writing $L=2t\sum_{k\ge0}q_k t^{2k}$ in the differential equation
gives $q_0=1$ and
$(m+2k)q_k=-(m-2k)q_{k-1}$. Since $q_h=0$, the series terminates
and the recurrence gives $L=2tQ(t^2)$. Termwise integration proves
\eqref{eq:evenI}.

For odd $m=2p+1$, $F$ is entire and $F(z+i\pi)=F(z)+F(i\pi)$.
Integrating $\sin^{2p}$ on $[0,\pi]$ gives
$\eta=im(-1)^p\pi\binom{2p}{p}/4^p=i(-1)^p/\kappa$.
The function $\Delta(z)=\eta/\sinh^r z$ is $i\pi$-periodic, and
$L(z+i\pi)=L(z)+\Delta(z)$. For odd $j$ set
\[
 f_j(z)=\frac{L(z)^j}{\sinh z},\qquad
 g_j(z)=\frac{\Delta(z)^j}{\sinh z}\,
                 E_j\left(\frac{mF(z)}{\eta}\right).
\]
The Euler polynomial identity gives
$g_j(z)-g_j(z+i\pi)=2f_j(z)$.
Integrate $g_j$ counterclockwise around the rectangle with vertical
sides at $\pm R$ and horizontal sides at heights $\pm\pi/2$.
On the vertical sides $L=O(1)$, $\Delta=O(e^{-rR})$ and
$1/\sinh z=O(e^{-R})$. On expanding the Euler polynomial we thus
see that the integrals over both sides tend to zero. The horizontal
sides together give twice the integral of $f_j$ along the lower side.
As $f_j$ is regular at zero and decays uniformly at both ends of the
strip, we may shift the limiting line of integration to the real
axis. By evenness the resulting integral, including the factor of
two, is $4\mathcal I_j$. The only possible pole of $g_j$ inside the
rectangle is at zero. The residue theorem therefore gives
$4\mathcal I_j=2\pi i\operatorname{Res}_{z=0}g_j(z)$, as claimed.
\end{proof}

For even $m$, both $a_m$ and $b_m\kappa^\delta/\Gamma(\delta)$
are rational multiples of $\pi^{m/2}$. For odd $m=2p+1$ they belong to
$\pi^{p+1}\mathbb Q[\pi^2]$. Indeed, in \eqref{eq:oddI} only odd
powers of $\eta$ contribute, since $F$ is odd and $rj$ is even.
After multiplication by $\pi i$, the moments are in
$\pi^2\mathbb Q[\pi^2]$. The assertions follow from
\eqref{eq:masterpair} by the gamma recurrence.

\paragraph{Volume and surface area in a horoball.}
The constants in the low-intensity asymptotics of Besau, Gusakova
and Th\"ale \cite[Corollary~19]{BGT} can now be evaluated for every
$d=m+1\ge4$. In their notation $\Delta_m=|T|$, and integration in
the vertical coordinate gives
$G_{m+1,0}=\frac1m\int_T(1-|y|^2)^{-m/2}\dd y$.
Their spherical measure has total mass $m\nu_m$. Hence the definition
following (8) in \cite{BGT} gives $C_{m+1,0}=(m\nu_m)^{m+1}U/m^m$,
and \eqref{eq:shapesVW} yields
\[
 C_{m+1,0}=\frac{(m+1)\nu_m^m}{(m-1)!\,m^{m-1}}a_m,\qquad
 C_{5,0}=\frac{473\pi^{10}}{7962624}.
\]
Thus $a_m$ is the coefficient of the linear term in the intensity
expansion of the expected local volume ratio.

To compute the surface area constant, observe that the facet
opposite infinity lies on the graph $t=\sqrt{1-|y|^2}$ over $T$.
Its induced metric is $t^{-2}(I+yy^\top/t^2)$, so
$G_{m+1,1}=\int_T(1-|y|^2)^{-(m+1)/2}\dd y$. Thus
\begin{equation}\label{eq:surface}
 C_{m+1,1}=\nu_m^{m+1}G(1)
          =\frac{(m+1)\nu_m^{m+1}}{m!(m-1)^m}.
\end{equation}
The last equality follows by monotone convergence in
\eqref{eq:weightedG}, since
$D(1)=m\E[(1+u_1)/(m-1)]=m/(m-1)$ by conditional symmetry.
Equivalently, $G(1)=\E|T|\,\mathrm{IDV}_m$, where $\mathrm{IDV}_m$
is the mean hyperbolic volume of the typical ideal Delaunay simplex.
This follows by the gamma recurrence from the formulas for $\E|T|$
in \cite[(1.1) and the following line, $d=q=m$]{DT} and
$\mathrm{IDV}_m$ in \cite[arXiv version, (4.13), Theorem~4.7]{DCE}.

At $m=2$, substitution of $\nu_2=\pi$ and $a_2=\pi/2$ into the
expressions for $C_{m+1,0}$ and $C_{m+1,1}$ recovers
$C_{3,0}=3\pi^3/4$ and $C_{3,1}=3\pi^3/2$, in agreement with
\cite[Proposition~20]{BGT}.

\subsection{Asymptotic expansion of the uniform mean}\label{sec:uniformfull}
We now derive \eqref{eq:masterpair} from the exact formula of
Kabluchko and Schange \cite[Theorem~3.1, (3.5), and
Theorems~3.4--3.5]{KS} for the expected hyperbolic volume.
For even $m$ the empty subset contributes the logarithmic term.

\begin{lem}\label{lem:exactshort}
Let $n\ge m+2$, $P(x)=c\int_{-\pi/2}^x\cos^r u\dd u$ and
$p(t)=c\int_0^t\sin^r u\dd u$. Put
\[
 \mathcal J=\{j:1\le j\le m,\ j\equiv m\pmod 2\},\qquad
 B_j(n)=\int_{-\pi/2}^{\pi/2}\cos^{rj-1}x\,P(x)^{n-j}\dd x .
\]
Define
\[
 \Lambda_j=2\nu_m\,rj\,(-1)^{(m-j)/2}\kappa^j\mathcal I_j,\qquad
 R_n=\int_0^{\pi/2}\frac{1-(1-p(t))^n-p(t)^n}{\sin t}\dd t.
\]
Then
\begin{equation}\label{eq:finiten}
 M_n(1)=Z_m(n)+\sum_{j\in\mathcal J}\Lambda_j\binom nj B_j(n),
 \quad
 Z_m(n)=
 \begin{cases}
 (-1)^{(m+1)/2}\pi\nu_m,&m\text{ odd},\\
 2(-1)^{m/2}\nu_m R_n,&m\text{ even}.
 \end{cases}
\end{equation}
\end{lem}

\begin{proof}
In \cite[(3.5)]{KS} take $d=m+1$, $\beta_i=-1$ for every $i$ and
$\beta=(q-m-2)/2$ with $0<q<1$. Write
\[
 A_j(q)=\int_{\R}\frac{P(ix)^j}{\cosh^{1+rj+q}x}\dd x,\qquad
 B_j(q;n)=\int_{-\pi/2}^{\pi/2}\cos^{rj-1+q}x\,P(x)^{n-j}\dd x.
\]
Put $H(q)=\pi^{(m-1)/2}\Gamma((q-m)/2)/\Gamma((1+q)/2)$.
The expected volume of the hull with respect to the density
$(1-|z|^2)^\beta$ is
\begin{equation}\label{eq:regular}
 H(q)\left[\pi-\sum_{\substack{0\le j\le m\\j\equiv m\ (2)}}
  \binom nj (rj+q)A_j(q) B_j(q;n)\right].
\end{equation}
Here $2\gamma_i=r$ and $q=2\beta+d+1$ in the notation of \cite{KS}.
We have included the normalizing factors in the $n$ copies of $P$.
As $q\downarrow0$ the density increases to the hyperbolic volume
density, so the mean converges to $M_n(1)$ by monotone convergence.

For $j\ge1$ the contour shift of \cite[Section~4.3.1]{KS}, with
$q$ retained in the exponent, gives
\begin{equation}\label{eq:shift}
 A_j(q)=2\kappa^j\cos\left(\frac{(j-1-q)\pi}{2}\right)
           \int_0^\infty\frac{L(x)^j}{\sinh^{1+q}x}\dd x.
\end{equation}
Indeed, choose the branch of $\log\cosh z$ that is real on $\R$
and shift the line of integration to $\Im z=\pi/2$. For $x>0$,
$P(i(x+i\pi/2))=i^m c\int_0^x\sinh^r u\dd u$ and
$\cosh(x+i\pi/2)=i\sinh x$. The contribution from the negative
half-line is the complex conjugate of that from the positive
half-line. At $i\pi/2$ the numerator vanishes to order $mj$, so the
integrand is $O(|z-i\pi/2|^{j-1-q})$ on a small semicircle below
this point. The integral over the semicircle tends to zero since
$j>q$. On the vertical sides the integrand is
$O(e^{-(1+q)|\Re z|})$. This proves \eqref{eq:shift}. By dominated
convergence the integral on the right tends to $\mathcal I_j$ as
$q\downarrow0$.

For odd $m$, $H(0)=(-1)^{(m+1)/2}\nu_m$. For even $m$,
$qH(q)\to2(-1)^{m/2}\nu_m/\pi$ and the cosine in
\eqref{eq:shift} for even $j>0$ is
$(-1)^{j/2-1}\sin(\pi q/2)$. Thus for both parities
$-(rj+q)H(q)A_j(q)\to\Lambda_j$. Compare also the evaluation
of the derivative in \cite[Lemma~4.12]{KS}.

For even $m$ we combine the $j=0$ term with $\pi$ before taking the limit.
The beta integral gives
$q A_0(q)\int_0^{\pi/2}\sin^{q-1}t\dd t=\pi$.
Splitting $B_0(q;n)$ at zero now gives
\[
 \pi-q A_0(q)B_0(q;n)
 =q A_0(q)\int_0^{\pi/2}
   [1-(1-p(t))^n-p(t)^n]\sin^{q-1}t\dd t.
\]
For fixed $n$ the bracket is $O_n(t^m)$ at zero, and $A_0(0)=\pi$.
Taking the limit in \eqref{eq:regular} proves \eqref{eq:finiten}.
\end{proof}

\paragraph{Mean volumes of beta simplices.}
Let $3\le j\le m+2$ and $j\equiv m\pmod 2$. Denote by $V_{m,j}$
the mean hyperbolic volume of the simplex spanned by $j$ independent
points in the Klein $(j-1)$-ball with common beta parameter
$(m-j)/2$. Thus the Euclidean density is proportional to
$(1-|x|^2)^{(m-j)/2}$ for $j<m+2$, and at $j=m+2$ the points are
uniformly distributed on the boundary. Taking $2\gamma_i=r$ in
\cite[Corollary~3.9, (3.17)--(3.18)]{KS} yields
\begin{equation}\label{eq:othermeans}
 V_{m,j}=\frac{4\pi^{(j-1)/2}\Gamma(1+rj/2)}
 {\Gamma(j/2)\Gamma((1+rj)/2)}\kappa^j\mathcal I_j .
\end{equation}
In fact the integral in \cite[(3.17)--(3.18)]{KS}, multiplied by
$c^j$, is $A_j(0)$ for odd $j$ and $A_j'(0)$ for even $j$.
Both values follow from \eqref{eq:shift}. In particular,
$\mathcal I_m$ is proportional to the mean hyperbolic volume of a
simplex spanned by uniformly distributed interior points in the
Klein $(m-1)$-ball. For instance,
$V_{4,4}=43\pi/1260$ and $a_4=(77\pi/36)V_{4,4}$.

For $m=2h$ and $j=2\ell$, the polynomial in \cite[(4.11)]{KS}
is $\binom{m-1}{h-1}Q(v)$. Since
$c\,\mathrm B(h,h)\binom{m-1}{h-1}=2\kappa$, that equation gives
\[
 A'_j(0)=(-1)^{\ell+1}\frac\pi2(2\kappa)^j
 \int_0^1 v^{\ell-1}Q(v)^j\dd v
 =(-1)^{\ell+1}\pi\kappa^j\mathcal I_j .
\]
For odd $m,j$, put $N=rj+1$. Reflection gives
$P(-ix)=1-P(ix)$ and $E_j(1-u)=-E_j(u)$, so $P(ix)^j$ in $A_j(0)$
may be replaced by $P(ix)^j-E_j(P(ix))$. The polynomial $u^j-E_j(u)$
is even by the same reflection formula and the defining identity
for $E_j$. For each power $k<j$ occurring in it, take
$\alpha=r$, $\nu=j+1/r$, $\kappa_{\rm there}=\nu-k$ in
\cite[Proposition~5.14, (5.31)]{Kab}. The required parity condition
holds since $\alpha\kappa_{\rm there}+k=N-(r-1)k$ is odd. Summing the
resulting residues gives
\[
 A_j(0)=\pi\operatorname{Res}_{w=0}
 \frac{p(w)^j-E_j(p(w))}{\sin^N w}.
\]
Since $p(w)^j$ vanishes to order $mj\ge N$, it contributes no residue.
Putting $w=-iz$ gives $p(-iz)=mF(z)/\eta$, and \eqref{eq:shift} recovers
\eqref{eq:oddI}.

\begin{thm}\label{thm:uniformall}
Let $\rho_j=rj/m$ and
\[
 \Phi_m(z)=\sum_{\ell\ge0}
   \frac{m}{m+2\ell}\binom{2\ell}{\ell}(z/4)^\ell,\qquad
 d_{j,k}=\frac{\rho_j-1}{\rho_j-1+\delta k}
        [z^k]\Phi_m(z)^{1-\rho_j-\delta k}.
\]
Write $\gamma_E$ for Euler's constant and set
\[
 Z_m^*(n)=
 \begin{cases}
 (-1)^{(m+1)/2}\pi\nu_m,&m\text{ odd},\\[2pt]
 \dfrac{2(-1)^{m/2}\nu_m}{m}
 [\log(2^m\kappa n)+\gamma_E],&m\text{ even}.
 \end{cases}
\]
For fixed $m\ge3$, as $n\to\infty$,
\begin{equation}\label{eq:allpowers}
 M_n(1)=Z_m^*(n)+
 \sum_{j\in\mathcal J}\sum_{k=0}^{\lfloor j/2\rfloor}
 \frac{\Lambda_j d_{j,k}\Gamma(\rho_j+\delta k)}
      {m\,j!\,\kappa^{\rho_j+\delta k}}\,n^{(j-2k)/m}
 +O_m(n^{-\epsilon_m}),
\end{equation}
where $\epsilon_m=1/m$ for odd $m$ and $2/m$ for even $m$.
\end{thm}

\begin{proof}
In $B_j(n)$ change variables to $y=1-P(x)$ and write
$s=\cos x$ as a function of $y$. Then
\[
 B_j(n)=c^{-1}\int_0^1s^{m(\rho_j-1)}(1-y)^{n-j}\dd y.
\]
Near $y=0$, expanding $(1-s^2)^{-1/2}$ in the cap integral
gives $y=\kappa s^m\Phi_m(s^2)$. With $v=s^2$ and
$w=(y/\kappa)^\delta$ we have $v=w\Phi_m(v)^{-\delta}$ and
\[
 s^{m(\rho_j-1)}=(y/\kappa)^{\rho_j-1}\Phi_m(v)^{1-\rho_j}.
\]
Lagrange inversion gives $[w^k]\Phi_m(v)^{1-\rho_j}=d_{j,k}$.
For $k=0$ this coefficient is one. For $k\ge1$ it is the coefficient
of $z^{k-1}$ in $(1-\rho_j)\Phi_m'(z)\Phi_m(z)^{-\rho_j-\delta k}/k$.
Writing the latter as a multiple of the derivative of
$\Phi_m^{1-\rho_j-\delta k}$ gives the stated expression. The
denominator is nonzero since $rj-m+2k\ne0$.

For fixed $j$, truncation after $k=\lfloor j/2\rfloor$ leaves a
remainder bounded near zero by a constant times the next power of $w$.
The integral away from zero is exponentially small in $n$, since the
singularity at the other endpoint is integrable. We integrate each
term of the expansion by the beta integral. For $u=\rho_j+\delta k$,
\[
 \binom nj\mathrm B(u,n-j+1)=
 \frac{\Gamma(u)}{j!}\frac{\Gamma(n+1)}{\Gamma(n-j+1+u)}
 =\frac{\Gamma(u)}{j!}n^{j-u}(1+O_m(n^{-1})).
\]
For $(j,k)=(m,0)$ the quotient of gamma functions is exactly $n$.
Every other retained exponent is at most $1-2/m$, so the total
error from these quotients is $O_m(n^{-2/m})$. The next power of
$w$ gives exponent $-1/m$ for odd $j$ and $-2/m$ for even $j$,
as required in \eqref{eq:allpowers}.

For even $m$ it remains to expand $R_n$. Change variables from
$t$ to $p=p(t)$ and put
\[
 D_*(p)=\frac{1}{\sin t}\frac{\dd t}{\dd p}-\frac1{mp}.
\]
The cap expansion gives $D_*(p)=O(p^{\delta-1})$ at zero.
Evaluating the primitive $\log\tan(t/2)-(\log p)/m$ at the
endpoints gives $\log 2+\log(2\kappa)/m$ for the integral of
$D_*$ from zero to $1/2$. In this part of $R_n$ we may replace
the bracket by one at a cost of $O_m(n^{-\delta})$, by the beta
integral. For the singular part we use
$\int_0^{1/2}[1-(1-p)^n-p^n]\dd p/p=H_n-\log2+O(2^{-n})$,
where $H_n=\sum_{k=1}^n k^{-1}$. The asymptotic expansion of
$H_n$ now gives $Z_m^*(n)$.

The leading term in \eqref{eq:allpowers} comes from $(j,k)=(m,0)$.
The pairs $(m,1)$ and $(m-2,0)$ give the coefficient of
$n^{1-2/m}$. Since $d_{m,1}=-m(m-2)/(2(m+2))$, we recover
\eqref{eq:masterpair}.
\end{proof}

\paragraph{Comparison with the volume of a truncated hyperbolic ball.}
In Graham's radial expansion \cite[(3.7) and the computation
following it]{Graham}, the constant term for odd boundary dimension
is $(-1)^{(m+1)/2}\pi\nu_m$. For even $m$ the coefficient of
$\log(1/\varepsilon)$ is $2(-1)^{m/2}\nu_m$. With
$\varepsilon=n^{-1/m}$ these two coefficients agree with the
corresponding ones in \eqref{eq:allpowers}. For even $m$ the
constant term in the random hull expansion depends also on the
cap distribution and the summands with $j=2k$.

\paragraph{The expansion in $\HH^5$.}
Here \eqref{eq:finiten} reduces to
\[
 M_n(1)=\pi^2\left(R_n
 -\frac{19}{64}\binom n2 B_2(n)
 +\frac{473}{20480}\binom n4 B_4(n)\right).
\]
Since $P(x)=(2+3\sin x-\sin^3 x)/4$, the substitution $z=\sin x$
gives polynomial integrands in both $B_2(n)$ and $B_4(n)$.
Writing $P_z=(2+3z-z^3)/4$ gives
\[
 R_n=\frac12\int_{-1}^1\frac{1-P_z^n-(1-P_z)^n}{1-z^2}\dd z ,
\]
whose numerator is divisible by $1-z^2$.
At $n=6$ the three contributions divided by $\pi^2$ are
$1758359/2450448$, $-53789/68068$ and $2279/30940$.
Their sum $943/942480$ agrees with \cite[Example~4.8]{KS}.

In the notation of Theorem~\ref{thm:uniformall},
$\Phi_m(v)=1+v/3+3v^2/16+O(v^3)$ and hence
\[
 v=w-w^2/6-7w^3/288+O(w^4),\qquad
 v^4=w^4(1-2w/3+5w^2/72+O(w^3)).
\]
The terms $(j,k)=(2,1)$ and $(4,2)$ contribute $19\pi^2/108$
and $10a_4/9$, respectively, to the constant term. Since
$2^4\kappa=3$, we obtain
\begin{equation}\label{eq:fullfour}
 \begin{aligned}
 M_n(1)={}&a_4 n-b_4\sqrt n
       +\frac{\pi^2}{4}\bigl(\log(3n)+\gamma_E\bigr)\\
          &+\frac{1499\pi^2}{5832}+O(n^{-1/2}).
 \end{aligned}
\end{equation}
The coefficient $\pi^2/4$ of $\log n$ comes entirely from the empty
subset in \eqref{eq:regular}.

\subsection{Dependence on the sampling density}
\begin{cor}\label{cor:path}
Under the assumptions of Theorem~\ref{mean} let
$\mathcal S(f)=\int K_f f\dd\sigma$. For $m\ge3$,
\begin{equation}\label{eq:path}
 M_n(f)-M_n(1)=-b_m n^{1-2/m}(\mathcal S(f)-1)+O_f(n^{1-4/m}).
\end{equation}
In particular
\begin{align*}
 m=3:\quad M_n(f)&=a_3 n-b_3 n^{1/3}\mathcal S(f)
    +4\pi^2/3+O_f(n^{-1/3}),\\
 m=4:\quad M_n(f)&=a_4 n-b_4\sqrt n\,\mathcal S(f)
    +(\pi^2/4)\log n+O_f(1).
\end{align*}
\end{cor}
\begin{proof}
Put $f_t=1+t(f-1)$, $q=(m-2)/(2m)$ and
$\mathcal L=1-4\Delta/[m(m-2)]$. By \eqref{curv},
$\mathcal L f_t^q=f_t^{1-q}K_{f_t}$. Since $\mathcal L$ is
self-adjoint, differentiating $\mathcal S(f_t)=\int f_t^q\mathcal L f_t^q
\dd\sigma$ gives $2q\int(f-1)K_{f_t}\dd\sigma$.
On differentiating the product measure in $M_n(f_t)$, the $n$
terms agree by symmetry. Since $\int(f-1)\dd\sigma=0$, we may
subtract the volume of the hull of the remaining $n-1$ points from
the integrand. Thus
\[
 \frac{\mathrm d}{\mathrm dt}M_n(f_t)=n\int(f(x)-1)
 \E_{f_t}D_xF(\X_{n-1})\dd\sigma(x).
\]
The densities $f_t$ have a common positive lower bound and uniformly
bounded $C^4$ norms, so Lemma~\ref{increment} applies uniformly in
$t$. Its constant term integrates to zero. Using $B_m=-2qb_m$ from
Section~\ref{uniform} and integrating over $0\le t\le1$ now gives
\eqref{eq:path}, since $n(n-1)^{-2/m}=n^{1-2/m}+O(n^{-2/m})$.
The two special cases follow from \eqref{eq:allpowers}.
\end{proof}

For $m=4$ the estimate leaves open whether the bounded remainder
converges for an arbitrary positive $C^4$ density.

\subsection*{Computational materials}
The files in~\cite{ScriptsData} contain the programs and tables for the
simulations and the lattice construction. Separate programs compare
\eqref{eq:closed4} with numerical quadrature, evaluate
\eqref{eq:masterpair} and check \eqref{eq:fullfour}. The proofs
are independent of the simulations.

\bigskip
\noindent\textbf{Declaration of generative AI use.} During this work, the authors used OpenAI's ChatGPT and Anthropic's Claude as research assistants to explore candidate proof strategies, check intermediate derivations, generate scripts for numerical verification, summarize background literature, and improve the clarity, structure, and language of the manuscript. The authors checked the proofs and derivations, verified the cited sources, reviewed and tested all code, revised the manuscript in full, and take full responsibility for the content of the paper.

\end{document}